\documentclass[12pt]{article}

\usepackage[T1]{fontenc}
\usepackage{newpxtext,newpxmath}
\usepackage[margin=1in]{geometry}
\usepackage{mathtools}
\usepackage{booktabs}
\usepackage{array}
\usepackage{float}
\usepackage[dvipsnames]{xcolor}
\usepackage{microtype}
\usepackage{tikz}
\usetikzlibrary{arrows.meta,calc}
\usepackage{pgfplots}
\pgfplotsset{compat=1.18}

\newcommand{\E}{\mathbb{E}}
\newcommand{\Prob}{\mathbb{P}}
\newcommand{\R}{\mathbb{R}}
\newcommand{\Var}{\mathbb{V}}
\newcommand{\eqdef}{\vcentcolon=}

\DeclareMathOperator{\Exponential}{Exponential}

\usepackage{amsthm}
\newtheorem{theorem}{Theorem}[section]
\newtheorem{lemma}[theorem]{Lemma}
\newtheorem{proposition}[theorem]{Proposition}
\newtheorem{corollary}[theorem]{Corollary}
\theoremstyle{remark}
\newtheorem{remark}[theorem]{Remark}

\usepackage{natbib}
\usepackage[hidelinks]{hyperref}

\newcommand{\PaperTitle}{The distance via the nearest defibrillator}

\newcommand{\PaperAuthor}{Paul Keeler}
\newcommand{\PaperAffiliation}{School of Mathematics and Statistics, University of Melbourne}
\newcommand{\PaperRevised}{%
  \number\day\space
  \ifcase\month\or January\or February\or March\or April\or May\or June\or
  July\or August\or September\or October\or November\or December\fi
  \space\number\year}
\newcommand{\PaperKeywords}{fetching problems; spatial routing; detour distances; volunteer emergency response; public access defibrillators}
\newcommand{\PaperMSC}{Primary 60D05; Secondary 60G55}
\long\def\PaperAbstractArxiv{%
We study the problem of a volunteer responder who must collect a public defibrillator before reaching a cardiac arrest victim. We compare two strategies: choose the defibrillator nearest the victim first, or choose the responder nearest the victim first. Responders and defibrillators form independent homogeneous Poisson point processes with densities $\lambda_X$ and $\lambda_Y$.

Both strategies reduce to first-hit searches. As route length grows, a disk or ellipse sweeps through possible locations until it reaches a Poisson point; the expected number of points swept out is its \emph{swept mass}. The swept mass of the disk that reaches the point fixed first and the swept mass of the second search are two independent unit-mean exponential variables, which give exact simulation and all moments. For the defibrillator-first route length $L_Y$ and responder-first route length $L_X$, with $\eta=\sqrt{\lambda_X/\lambda_Y}$, the means are $\E[L_Y]=1/(2\sqrt{\lambda_Y})+1/(2\sqrt{\lambda_X})$ and $\E[L_X]=\lambda_X^{-1/2}(1/2+8\eta^3/(1+4\eta+8\eta^2))$, and are equal at $\eta_c=(1+\sqrt{3})/4$.

In the responder-first strategy, a defibrillator lying near the direct route can be collected with little extra travel. This geometric advantage appears when defibrillators are abundant relative to responders: the mean extra distance beyond the responder's direct trip is asymptotic to $1/(2\sqrt{\lambda_Y})$ under the defibrillator-first strategy but $8\lambda_X\lambda_Y^{-3/2}$ under the responder-first strategy. The unexpected power $-3/2$, in place of the usual inverse-square-root dependence, follows from thin ellipse geometry: useful defibrillators lie in a narrow corridor around the direct route, where sideways displacement adds distance only to second order. The results give an analytically tractable benchmark for what we call fetching problems, in which an agent must collect a resource before reaching a target.
}

\begin{document}
\emergencystretch=2em

\title{\PaperTitle}
\author{\PaperAuthor\\[0.35em]\small \PaperAffiliation}
\date{}
\maketitle

\begin{abstract}
\PaperAbstractArxiv
\end{abstract}


\smallskip
\noindent\textbf{2020 Mathematics Subject Classification:} \PaperMSC

\section{Introduction}
\label{sec:introduction}

Someone suffers a cardiac arrest on a city street. A volunteer
responder must collect a defibrillator before reaching the victim, which leads to
two natural strategies. One strategy fixes the defibrillator nearest to the victim and
then alerts the responder nearest to that defibrillator. The other strategy alerts the
responder nearest to the victim and then chooses the defibrillator that gives
the shortest two-leg route. We compare the distances travelled under these two
strategies.

We suppose that volunteer responders and defibrillators are scattered at
random over the plane, independently of each other and with no region favoured
over another. In mathematical terms, they form two independent homogeneous
Poisson point processes, whose spatial mean densities $\lambda_X$ and
$\lambda_Y$ are the mean numbers of responders and defibrillators per unit
area.

\subsection{Related work}
\label{sec:related-work}

Several operations research studies consider where to place defibrillators.
\citet{chan2016deployment} develop public access defibrillator deployment
models using a spatial distribution of cardiac arrests to optimize coverage.
\citet{chan2018robust} later give a robust deployment model that allows for
uncertainty in future cardiac arrest locations. \citet{buter2024} study
strategic placement of defibrillators for retrieval by volunteer responders
through a data-driven facility location model. These papers ask where defibrillators
should be placed rather than how the travel distance behaves once responder
and defibrillator locations are random.

Poisson point processes and other tools from stochastic geometry have been used
extensively to model wireless networks and spatial routing; see, for example,
\citet{baccelli2009theory} and \citet{haenggi2013stochastic}. Specific geometric routing and transport network models include
\citet{keeler2010routing,keeler2012routing} and
\citet{hirsch2017traffic}.
The feasible regions used in Section~\ref{sec:string-swept-area}, and the derivation of a distribution from the
probability that such a region is empty, follow the greedy routing models of
\citet{keeler2010routing,keeler2012routing}.
Outside wireless networks, \citet{gobel2016bitcoin} use, in a model of Bitcoin
propagation delay, the same ellipse-and-mapping idea that appears in
Section~\ref{sec:string-swept-area}.

By contrast, we have found
little work applying these tools to systems in which volunteer responders
retrieve defibrillators. The work by \citet{vandenberg2025} comes closest on the responder
side, as they model the locations of available volunteers by a spatial Poisson
point process and derive the response time distribution of the first-arriving
volunteer before studying recruitment and survival outcomes. They explicitly
leave the coordination of responders and defibrillators, such as sending one
volunteer to fetch the nearest defibrillator, outside the scope of their model.
In a separate note on volunteer dispatch, the same authors describe routing
some volunteers to pick up a nearby defibrillator as a valuable
extension~\citep{henderson2022}.

In the Swedish dispatch system studied by \citet{matinrad2021}, some
volunteers are assigned to collect a defibrillator on the way, and their
travel time is computed along the shortest Euclidean route to the victim
through a defibrillator.
In an appendix to a study of dispatch policies, \citet{vandenberg2026}
simulate Poisson numbers of volunteers and defibrillators placed around the
victim and compute for each volunteer the shortest detour through a
defibrillator, but they use these detours only as inputs to a simulation and
derive no results about them.
The closest analytical model is that of \citet{lin2026}, who place Poisson responders
and equally spaced defibrillators on a circular road and derive the
probability that a defibrillator can be delivered within a given time, which
they use to compare fixed defibrillators with defibrillators carried in
vehicles.

The present paper addresses the gap left by these studies by modelling both responders and
defibrillators as Poisson point processes in the plane and studying the
complete two-leg route through a defibrillator. We are not aware of an earlier exact comparison
of the two sequential strategies in such a model.
% CITE-SHORTEST (restore when the shortest-distance paper is online):
% The global problem of
% choosing both points jointly, together with a broader discussion of emergency
% response and stochastic geometry, is studied separately~\citep{Keeler2026Shortest}.

\subsection{Main ideas and results}
\label{sec:main-ideas-results}

Under the defibrillator-first strategy, the defibrillator nearest to the victim
is fixed by design. Under the responder-first strategy, the nearest responder is
fixed first and the chosen defibrillator minimizes the complete two-leg distance;
it need not be the defibrillator closest to the responder or the victim in
Euclidean distance.

The two strategies share one physical picture: think of a given route length as
a piece of string. In the defibrillator-first strategy, first fix the nearest
defibrillator $Y_1$. As the available string length $d$ grows, the responder locations that can
complete a route through $Y_1$ form a disk centred at that defibrillator. The
first responder reached by this growing disk is then selected.
In the responder-first strategy, first fix the nearest responder $X_1$. As the available string length grows, the defibrillator locations that can
complete a route through that responder form an ellipse. Geometrically, a
defibrillator lying near the direct responder--victim path can be collected
without taking the responder far off course. The first defibrillator reached by
this growing ellipse is then selected. We call such a search, which ends when a
growing region first contains a point of the other process, a \emph{first-hit search}.

Once the first choice is fixed, map every possible second point to the route
length it would produce. These route lengths form a one-dimensional Poisson
point process. Measuring progress by the expected number of searched points
reached gives a unit-rate process, so the first encounter has a unit-mean
exponential distribution. Each strategy therefore yields two independent
exponential variables. Writing each pair as its total and fractional split
gives the standard beta--gamma factorization used for exact simulation and
moments.

The disk and ellipse searches give exact route distributions, moment formulas
and the mean crossover between the two strategies. For the defibrillator-first
strategy, the route length is a sum of two independent Rayleigh variables,
giving an explicit tail distribution. The direct responder-to-victim distance
is Rayleigh as well, which yields the exact mean detour, that is, the mean
extra distance beyond the responder's direct trip to the victim. When defibrillators are
abundant relative to responders, so $\lambda_X/\lambda_Y$ is small, the
responder-first mean detour has the unexpected order $\lambda_Y^{-3/2}$. The
thin ellipse explains this behaviour: useful defibrillators lie in a narrow
corridor around the direct responder--victim segment, while a small sideways
displacement changes the route only to second order.

The emergency response setting is one example of a broader class of problems
in which someone or something must collect a resource before reaching a target.
A courier may collect an item before delivery, a service worker may retrieve
equipment before attending a job, or a warehouse robot may fetch a component
before carrying it to an assembly station. We refer to such models as
\emph{fetching problems}. The present paper studies one fetching problem that
is simple enough to solve exactly, while the defibrillator application keeps
the geometry concrete.

The paper develops the model in Section~\ref{sec:model}, the common geometry
in Section~\ref{sec:string-swept-area}, the first-hit representations and
beta--gamma factorization in Section~\ref{sec:exact-simulation}, and the exact strategy calculations in
Sections~\ref{sec:defibrillator-first} and \ref{sec:responder-first}.
Section~\ref{sec:moments} then studies detours in a dense defibrillator
network before Section~\ref{sec:discussion} concludes.

\section{Model and the two strategies}
\label{sec:model}

Let the responder process $X$ and the defibrillator process $Y$ be independent
homogeneous Poisson point processes with spatial mean densities $\lambda_X$ and
$\lambda_Y$. We write $X(C)$ and $Y(C)$ for the random numbers of responders and
defibrillators in a planar region $C$, and $|C|$ for the area of this region,
so the expected numbers are $\lambda_X|C|$ and $\lambda_Y|C|$, respectively.
We write $x\in X$ for a generic responder location and $y\in Y$ for a generic
defibrillator location. Place the cardiac arrest victim at the origin
$o\in\R^2$, which spatial stationarity allows without loss of generality.

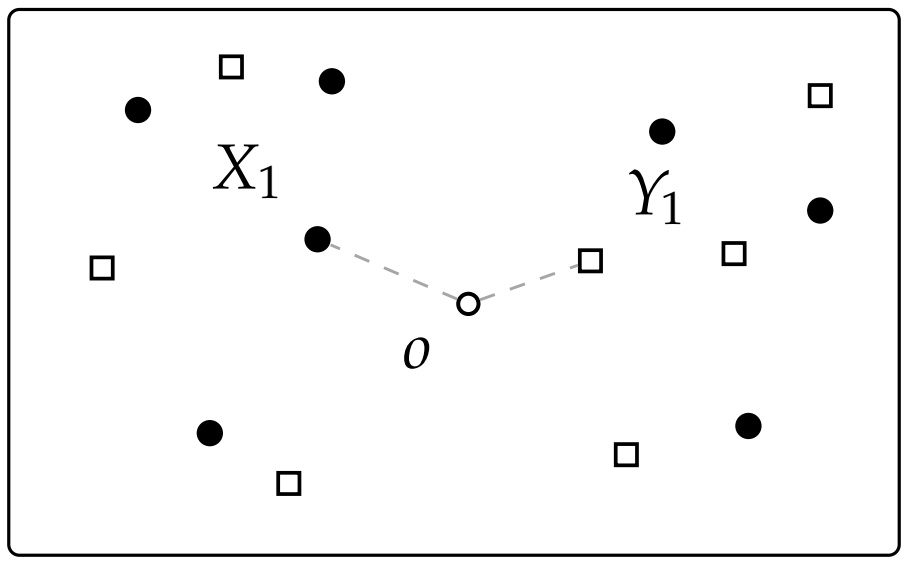
\begin{figure}[H]
\centering
\begin{tikzpicture}[
    x=0.95cm,y=0.95cm,
    responder/.style={circle,fill=black,inner sep=1.75pt},
    defib/.style={rectangle,draw=black,fill=white,inner sep=2.0pt,line width=0.7pt},
    victim/.style={circle,draw=black,fill=white,inner sep=1.35pt,line width=0.75pt},
    win/.style={draw=black,fill=none,rounded corners=2pt,line width=0.6pt},
    guide/.style={gray!70,line width=0.55pt,dashed}]

% Unfilled observation window.
\draw[win] (-3.1,-1.85) rectangle (3.1,1.95);

% victim
\node[victim] (o) at (0.10,-0.10) {};
\node[anchor=north east] at (0.02,-0.18) {$o$};

\node[responder] at (-2.20,1.25) {};
\node[responder] at (-1.70,-1.00) {};
\node[responder] at (-0.85,1.45) {};
\node[responder] at (1.45,1.10) {};
\node[responder] at (2.05,-0.95) {};
\node[responder] at (2.55,0.55) {};
\node[responder] (xone) at (-0.95,0.35) {};
\node[anchor=south east] at (-1.03,0.48) {$X_1$};

\node[defib] at (-2.45,0.15) {};
\node[defib] at (-1.55,1.55) {};
\node[defib] at (-1.15,-1.35) {};
\node[defib] at (1.20,-1.15) {};
\node[defib] at (1.95,0.25) {};
\node[defib] at (2.55,1.35) {};
\node[defib] (yone) at (0.95,0.20) {};
\node[anchor=south west] at (1.05,0.30) {$Y_1$};

% faint guides to the nearest points
\draw[guide] (o) -- (xone);
\draw[guide] (o) -- (yone);
\end{tikzpicture}
\caption{A schematic view of the model. Filled circles are the responder locations, which form a homogeneous Poisson point process $X$ of density $\lambda_X$, and open squares are the defibrillator locations, which form an independent homogeneous Poisson point process $Y$ of density $\lambda_Y$. The open circle marks the victim at the origin $o$. The nearest responder $X_1$ and nearest defibrillator $Y_1$ are also indicated, and their distances from the victim are the contact distances $S_X$ and $S_Y$.}
\label{fig:point-process-model}
\end{figure}

Let points $X_1$ and $Y_1$ be, respectively, the responder and defibrillator nearest
to the victim, and write the corresponding contact distances $S_X$ and $S_Y$ as
\begin{equation}
S_X\eqdef\|X_1\|,
\qquad
S_Y\eqdef\|Y_1\|.
\label{eq:contact-distances}
\end{equation}
Figure~\ref{fig:point-process-model} shows one realization of the two point
processes, together with the victim and the nearest points $X_1$ and $Y_1$.

For the nearest point to lie farther than distance $r$, the disk $B(o,r)$ of
radius $r$ centred at the victim must contain no point of the corresponding
process. This is the Poisson empty region,
or void, event. Its probability gives the contact distance tail distributions
\begin{equation}
\Prob(S_X>r)=e^{-\pi\lambda_Xr^2},
\qquad
\Prob(S_Y>r)=e^{-\pi\lambda_Yr^2},
\qquad r\ge0.
\label{eq:contact-tail}
\end{equation}
Thus the contact distances $S_X$ and $S_Y$ have Rayleigh distributions, which
are the standard planar Poisson contact laws; see
\citet[equations~(2.15)--(2.17)]{ChiuEtAl2013}. We
write $\operatorname{Rayleigh}(\lambda)$ for the Rayleigh distribution with
tail distribution $e^{-\pi\lambda r^2}$ and mean $1/(2\sqrt{\lambda})$, so the parameter
$\lambda$ is a spatial density and not the usual Rayleigh scale parameter. In
this notation, the contact distances $S_X$ and $S_Y$ have the
$\operatorname{Rayleigh}(\lambda_X)$ and $\operatorname{Rayleigh}(\lambda_Y)$
distributions, with means $1/(2\sqrt{\lambda_X})$ and
$1/(2\sqrt{\lambda_Y})$, respectively.

For a responder location $x$ and a defibrillator location $y$, define the two-leg distance
\begin{equation}
\ell(x,y)\eqdef\|x-y\|+\|y\|.
\label{eq:ell}
\end{equation}
This is the total distance travelled by that responder, whereas the second term
$\|y\|$ alone is the defibrillator-to-victim leg. Route length is the main
quantity of interest, and if responders travel at a common speed, dividing the
route length by that speed gives the travel time.

The two strategies differ only in which point is fixed first. The
defibrillator-first strategy fixes the nearest defibrillator $Y_1$ and then
chooses the responder giving the shortest two-leg route. Define the
defibrillator-first route length $L_Y$ by
\begin{equation}
L_Y\eqdef\min_{x\in X}\ell(x,Y_1).
\label{eq:DD}
\end{equation}
This minimum is attained almost surely. Let the selected responder
$X_Y$ be the almost surely unique point attaining it; equivalently,
$X_Y$ is the responder nearest to $Y_1$.

The responder-first strategy instead fixes the nearest responder $X_1$ and then
chooses the defibrillator giving the shortest two-leg route. Define the
responder-first route length $L_X$ by
\begin{equation}
L_X\eqdef\min_{y\in Y}\ell(X_1,y).
\label{eq:DR}
\end{equation}
This minimum is attained almost surely, since for any fixed route length
threshold $d$, every route of length at most $d$ uses a defibrillator in a
bounded disk, which contains only finitely many points. Let the selected defibrillator $Y_X$
be the almost surely unique point attaining the minimum. Table~\ref{tab:strategies} summarizes the two strategies and their notation.

\begin{table}[ht]
\centering
\small
\setlength{\tabcolsep}{3.5pt}
\renewcommand{\arraystretch}{1.15}
\begin{tabular}{>{\raggedright\arraybackslash}p{0.16\textwidth}
                >{\raggedright\arraybackslash}p{0.20\textwidth}
                >{\raggedright\arraybackslash}p{0.25\textwidth}
                >{\raggedright\arraybackslash}p{0.27\textwidth}}
\toprule
strategy & first choice & first choice contact distance & route length\\
\midrule
defibrillator-first
& nearest defibrillator $Y_1$
& $S_Y=\|Y_1\|$: Rayleigh, mean $1/(2\sqrt{\lambda_Y})$
& $\displaystyle L_Y=\ell(X_Y,Y_1)$\\[1.2ex]
responder-first
& nearest responder $X_1$
& $S_X=\|X_1\|$: Rayleigh, mean $1/(2\sqrt{\lambda_X})$
& $\displaystyle L_X=\ell(X_1,Y_X)$\\
\bottomrule
\end{tabular}
\caption{The two strategies. The first choice contact distances have the
Rayleigh distributions in expression~\eqref{eq:contact-tail}. The final column
gives the complete random route length after the first choice.}
\label{tab:strategies}
\end{table}

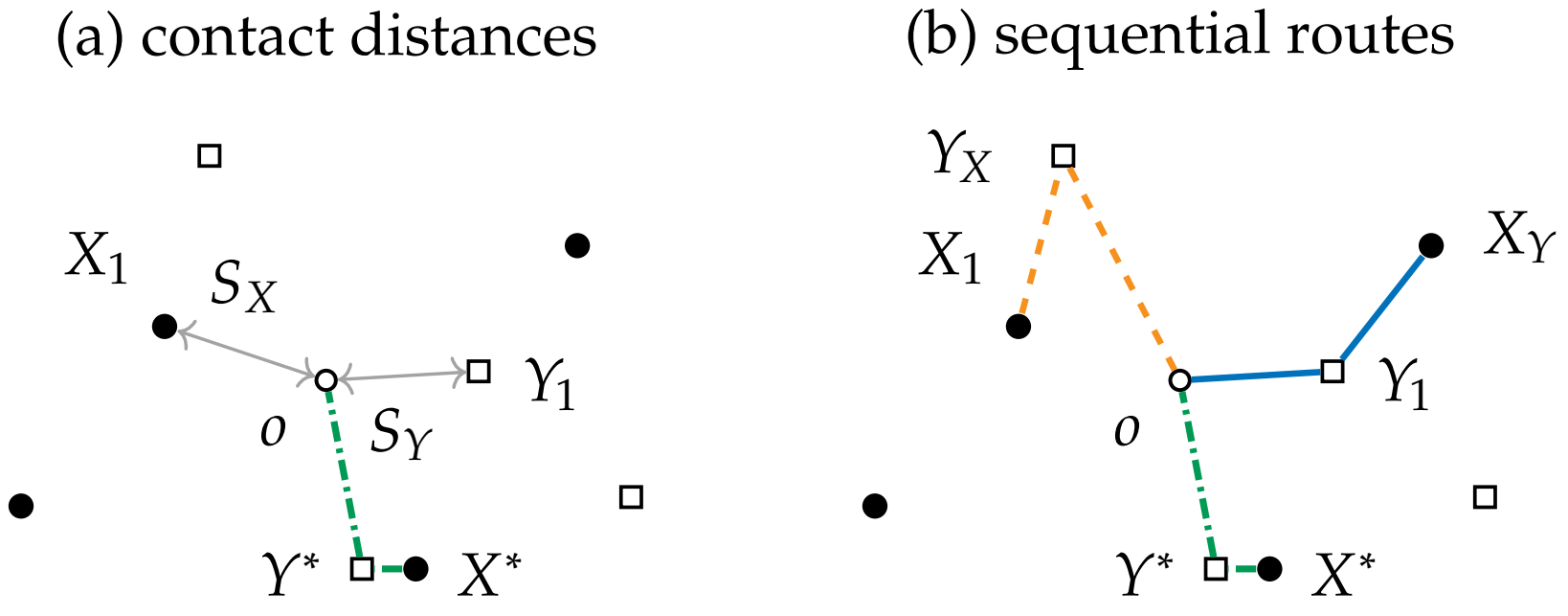
\begin{figure}[H]
\centering
\begin{tikzpicture}[
    x=1.24cm,y=1.24cm,
    responder/.style={circle,fill=black,inner sep=1.75pt},
    defib/.style={rectangle,draw=black,fill=white,inner sep=2.0pt,line width=0.7pt},
    victim/.style={circle,draw=black,fill=white,inner sep=1.35pt,line width=0.75pt},
    contact/.style={gray!72,line width=0.65pt,<->},
    routeD/.style={RoyalBlue,line width=1.25pt},
    routeR/.style={BurntOrange,line width=1.25pt,dashed},
    routeStar/.style={ForestGreen,line width=1.35pt,dash pattern=on 4pt off 1.4pt on 0.9pt off 1.4pt}]

\newcommand{\modelpoints}{%
  \node[victim] (o) at (0,0) {};
  \node[responder] (xone) at (-0.90,0.30) {};
  \node[responder] (xd) at (1.40,0.75) {};
  \node[responder] (xstar) at (0.50,-1.05) {};
  \node[responder] at (-1.70,-0.70) {};
  \node[defib] (yone) at (0.85,0.05) {};
  \node[defib] (yr) at (-0.65,1.25) {};
  \node[defib] (ystar) at (0.20,-1.05) {};
  \node[defib] at (1.70,-0.65) {};
}

\begin{scope}[xshift=-2.95cm]
\node[font=\normalsize] at (0,1.90) {(a) contact distances};
\modelpoints
\draw[contact] (o)--(xone);
\node[anchor=south] at (-0.45,0.26) {$S_X$};
\draw[contact] (o)--(yone) node[midway,below=2pt,text=black] {$S_Y$};
\draw[routeStar] (xstar)--(ystar)--(o);
\node[anchor=north east] at (-0.08,-0.08) {$o$};
\node[anchor=south east] at (-0.96,0.42) {$X_1$};
\node[anchor=west] at (0.98,-0.02) {$Y_1$};
\node[anchor=west] at (0.60,-1.08) {$X^*$};
\node[anchor=east] at (0.10,-1.08) {$Y^*$};
\end{scope}

\begin{scope}[xshift=2.95cm]
\node[font=\normalsize] at (0,1.90) {(b) sequential routes};
\modelpoints
\draw[routeD] (xd)--(yone)--(o);
\draw[routeR] (xone)--(yr)--(o);
\draw[routeStar] (xstar)--(ystar)--(o);
\node[anchor=north east] at (-0.08,-0.08) {$o$};
\node[anchor=south east] at (-0.96,0.42) {$X_1$};
\node[anchor=east] at (-0.90,1.25) {$Y_X$};
\node[anchor=west] at (1.56,0.80) {$X_Y$};
\node[anchor=west] at (0.98,-0.02) {$Y_1$};
\node[anchor=west] at (0.60,-1.08) {$X^*$};
\node[anchor=east] at (0.10,-1.08) {$Y^*$};
\end{scope}
\end{tikzpicture}
\caption{A conceptual view of the model on one fixed configuration. Filled
circles are responders and open squares are defibrillators. Panel (a) marks the
nearest responder $X_1$ and nearest defibrillator $Y_1$, together with their
contact distances $S_X$ and $S_Y$ from the victim $o$. Panel (b) shows the solid
defibrillator-first route, whose length is
$L_Y=\ell(X_Y,Y_1)$, and the dashed responder-first route,
whose length is $L_X=\ell(X_1,Y_X)$. The dash-dotted
route passes through the globally optimal pair $X^*,Y^*$.}
\label{fig:model-overview}
\end{figure}

For comparison, let the globally optimal route length $L^*$ choose both points
jointly:
\begin{equation}
L^*\eqdef\min_{x\in X,\,y\in Y}\ell(x,y).
\label{eq:Lstar}
\end{equation}
Let the responder $X^*$ and defibrillator $Y^*$ denote the almost surely unique
pair attaining this minimum.
% CITE-SHORTEST (restore when the shortest-distance paper is online; the
% sentence above then ends):
% pair attaining this minimum; this joint optimum is studied in detail
% separately~\citep{Keeler2026Shortest}.
In general, neither sequential strategy
need attain it. Panel (a) of Figure~\ref{fig:model-overview} shows the two
contact distances, and panel (b) shows a configuration in which the two
sequential routes and the globally optimal route use three different
responder--defibrillator pairs.

The comparison of the two strategies depends on the two densities mainly
through their ratio. Define the square-root density ratio $\eta$ by
\begin{equation}
\eta\eqdef\sqrt{\frac{\lambda_X}{\lambda_Y}}.
\label{eq:eta}
\end{equation}
Small values of the ratio $\eta$ mean that defibrillators are dense relative
to responders, whereas large values mean that responders are dense relative to
defibrillators.

\section{Available string length and swept area}
\label{sec:string-swept-area}

The two strategies in Table~\ref{tab:strategies} can be pictured with a
growing piece of string. Regard a route length threshold $d$ as an
\emph{available string length}: after the first
point is chosen, lengthening the string grows a feasible region in the other
point process, and the route length is the first string length for which that
region contains a point. The two strategies differ only in the shape of the
region and in which process supplies the first hit. We call the area of this
region the \emph{swept area}, and multiplying it by the spatial mean density of the
searched process gives the \emph{swept mass}, the expected number of searched points
in the swept region.

\subsection{The two growing regions}

Under the defibrillator-first strategy, fix a defibrillator location $y$. A string
of total length $d$ must first run from the victim at the origin $o$ to $y$.
The remaining length $d-\|y\|$ can reach any responder in a disk centred at
$y$. Define the feasible disk $D(y,d)$ by
\begin{equation}
D(y,d)\eqdef
\{x'\in\R^2:\|y\|+\|x'-y\|\le d\},
\qquad d\ge\|y\|.
\label{eq:defibrillator-disk}
\end{equation}
Thus $D(y,d)$ is the closed disk centred at $y$ with radius $d-\|y\|$.

Under the responder-first strategy, fix a responder location $x$, pin the two ends
of a string of total length $d$ at $x$ and the victim, and pull the string taut
around a possible defibrillator location $y'$. A defibrillator is feasible when
the two pieces of string fit within the available length $d$. Define the
feasible ellipse $E(x,d)$ by
\begin{equation}
E(x,d)\eqdef
\{y'\in\R^2:\|x-y'\|+\|y'\|\le d\},
\qquad d\ge\|x\|.
\label{eq:ellipse-set}
\end{equation}
Thus $E(x,d)$ is the closed ellipse whose two foci are the responder location
$x$ and the victim at the origin $o$, and whose major axis has length $d$. If
$s=\|x\|$, then at string length $d=s$ the feasible ellipse collapses to the
segment between the two foci, while for $d>s$ it has a nonempty interior.

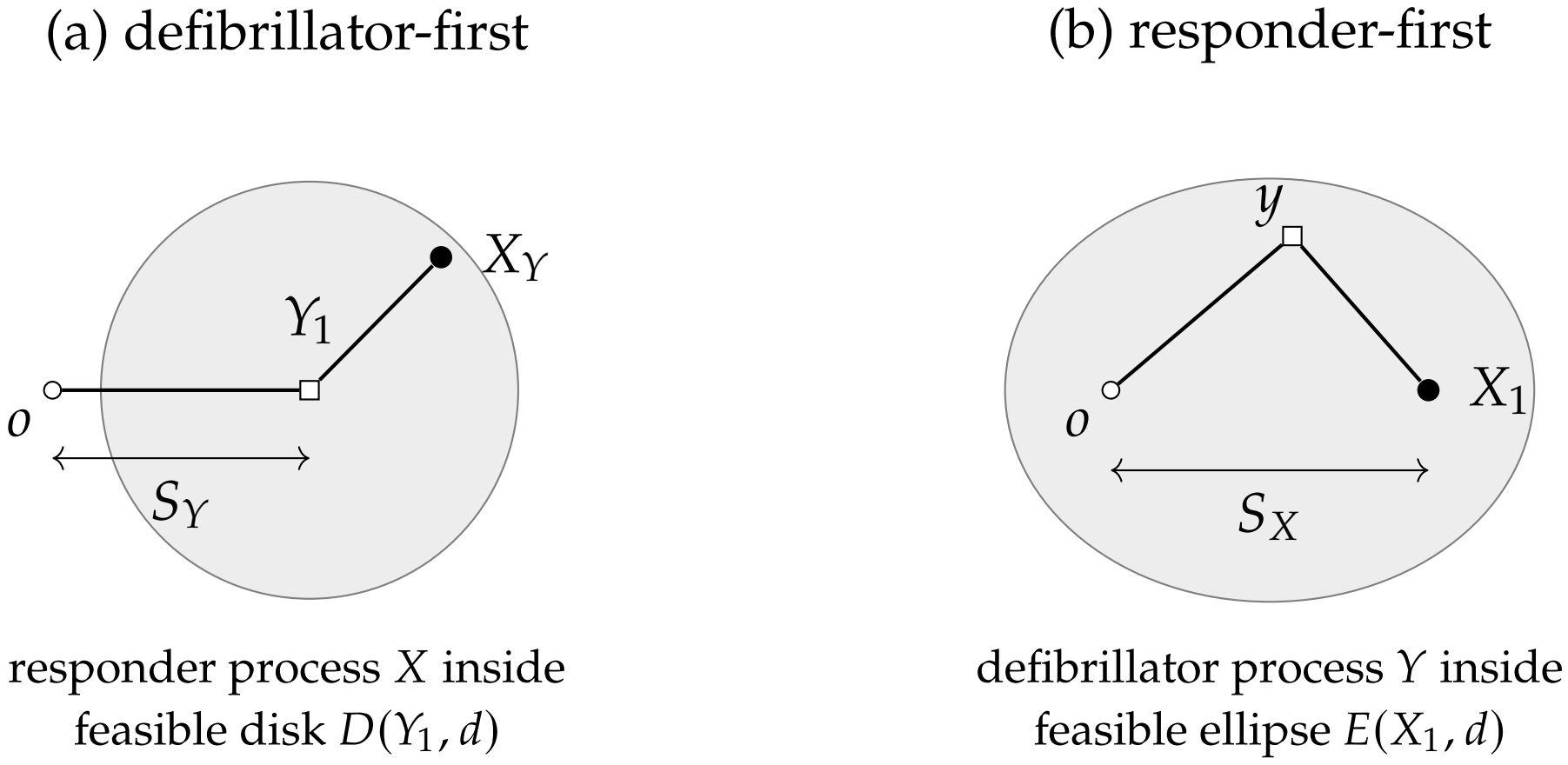
\begin{figure}[H]
\centering
\begin{tikzpicture}[scale=1.15,
    responder/.style={circle,fill=black,inner sep=1.7pt},
    defib/.style={rectangle,draw=black,fill=white,inner sep=2.0pt},
    victim/.style={circle,draw=black,fill=white,inner sep=1.3pt},
    path/.style={thick}]

%disk (defibrillator first)
\begin{scope}[xshift=-3.25cm]
\node at (0,2.25) {(a) defibrillator-first};
\coordinate (y2c) at (0.15,-0.10);
\draw[gray,fill=gray!14] (y2c) circle (1.38);
\node[victim] (o2) at (-1.55,-0.10) {};
\node[anchor=north east] at (-1.54,-0.1) {$o$};
\node[defib] (y2) at (y2c) {};
\node[anchor=south] at (0.15,0.08) {$Y_1$};
\node[responder] (x2) at (1.02,0.78) {};
\node[anchor=west] at (1.15,0.78) {$X_Y$};
\draw[path] (x2) -- (y2) -- (o2);
\draw[<->] (-1.55,-0.55) -- (0.15,-0.55);
\node[below] at (-0.70,-0.57) {$S_Y$};
\node[align=center,anchor=north] at (0,-1.68) {\footnotesize responder process $X$ inside\\[-1pt]\footnotesize feasible disk $D(Y_1,d)$};
\end{scope}

%ellipse (responder first)
\begin{scope}[xshift=3.25cm]
\node at (0,2.25) {(b) responder-first};
\fill[gray!14] (0,-0.10) ellipse (1.75 and 1.40);
\draw[gray] (0,-0.10) ellipse (1.75 and 1.40);
\node[victim] (o1) at (-1.05,-0.10) {};
\node[anchor=north east] at (-1.04,-0.1) {$o$};
\node[responder] (x1) at (1.05,-0.10) {};
\node[anchor=west] at (1.18,-0.10) {$X_1$};
\node[defib] (y1) at (0.15,0.92) {};
\node[anchor=south] at (0.0,0.85) {$y$};
\draw[path] (x1) -- (y1) -- (o1);
\draw[<->] (-1.05,-0.63) -- (1.05,-0.63);
\node[below] at (0,-0.65) {$S_X$};
\node[align=center,anchor=north] at (0,-1.68) {\footnotesize defibrillator process $Y$ inside\\[-1pt]\footnotesize feasible ellipse $E(X_1,d)$};
\end{scope}

\end{tikzpicture}
\caption{The two strategies at a common route length threshold $d$.
Under the defibrillator-first strategy, fixing the nearest defibrillator $Y_1$ fixes
its contact distance $S_Y$ from the victim and leaves the feasible disk $D(Y_1,d)$ of
feasible responder locations. Under the responder-first strategy, fixing the nearest
responder $X_1$ fixes its contact distance $S_X$ from the victim and leaves the feasible
ellipse $E(X_1,d)$ of defibrillator locations.}
\label{fig:threshold-searches}
\end{figure}

As the string length $d$ grows, the route is completed when the corresponding
feasible region first contains a point of the other process. With the contact
distances $S_Y=\|Y_1\|$ and $S_X=\|X_1\|$ in
definition~\eqref{eq:contact-distances}, each route length is
therefore the first string length at which its feasible region is hit,
\begin{equation}
L_Y
=\min\{d\ge S_Y:X(D(Y_1,d))\ge1\},
\label{eq:DD-first-hit}
\end{equation}
and
\begin{equation}
L_X
=\min\{d\ge S_X:Y(E(X_1,d))\ge1\}.
\label{eq:DR-first-hit}
\end{equation}
The additional string length beyond $d=S_X$ required to reach a defibrillator
is the extra travel $L_X-S_X$ studied in Sections~\ref{sec:responder-first}
and \ref{sec:moments}.
Figure~\ref{fig:threshold-searches} places the two threshold searches side by
side: a disk after fixing the nearest defibrillator and an ellipse after fixing
the nearest responder.

The areas of the two feasible regions drive the first-hit probabilities.

\begin{lemma}[Areas of the feasible regions]
\label{lem:feasible-region-areas}
For distances $s$ and $d$ satisfying $0\le s\le d$, let the fixed
defibrillator location $y$ satisfy $\|y\|=s$. The feasible disk area is
\begin{equation}
A_D(s,d)\eqdef |D(y,d)|
=
\pi(d-s)^2.
\label{eq:disk-area}
\end{equation}
If the fixed responder location $x$ satisfies $\|x\|=s$, the feasible ellipse area
is
\begin{equation}
A_E(s,d)\eqdef |E(x,d)|
=
\pi d(d^2-s^2)^{1/2}/4.
\label{eq:ellipse-area}
\end{equation}
\end{lemma}

\begin{proof}
The disk has radius $d-s$, so its area is immediate. For the ellipse, the two
foci are separated by distance $s$ and the total string length is $d$.
Hence its semi-major axis is $d/2$ and its semi-minor axis is
$(d^2-s^2)^{1/2}/2$, which gives the stated area.
\end{proof}

\begin{figure}[ht]
\centering
\begin{tikzpicture}[scale=0.72,
  responder/.style={circle,fill=black,inner sep=1.8pt},
  defib/.style={rectangle,draw=black,fill=white,inner sep=2pt},
  victim/.style={circle,draw=black,fill=white,inner sep=1.4pt}]
  \fill[gray!12] (0,0) ellipse (2.75 and 1.65);
  \draw[gray] (0,0) ellipse (2.75 and 1.65);
  \node[victim] (o) at (-2,0) {};
  \node[below left] at (o) {$o$};
  \node[responder] (x) at (2,0) {};
  \node[below right] at (x) {$x$};
  \node[defib] (y) at (0.45,1.62) {};
  \node[above] at (y) {$y$};
  \draw[thick] (x)--(y)--(o);
  \draw[<->] (-2,-0.48)--(2,-0.48);
  \node[below] at (0,-0.48) {$s$};
  \node at (0,-1.95) {feasible ellipse $E(x,d)$, \quad $d=s+t$};
\end{tikzpicture}
\caption{The responder location $x$ and the victim at origin $o$ are the foci of the feasible
ellipse generated by available string length $d=s+t$. A defibrillator at location
$y$ lies on its boundary when the route equation
$\ell(x,y)=\|x-y\|+\|y\|=d$ holds. At the route length threshold $d=s$ the
ellipse collapses to the direct segment from the responder location $x$ to the origin $o$.}
\label{fig:feasible-ellipse}
\end{figure}
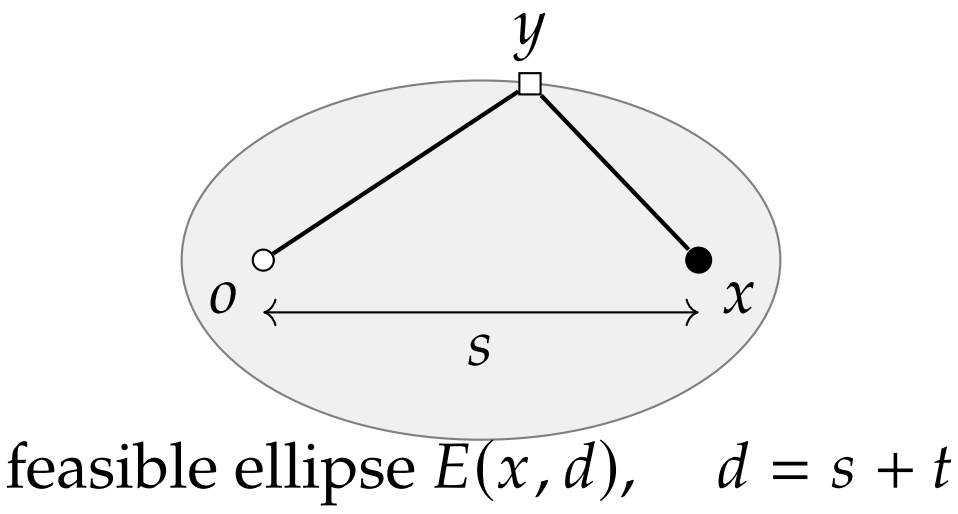

For a detour allowance $t\ge0$, put the route length threshold $d=s+t$.
The feasible disk then has area $A_D(s,s+t)=\pi t^2$, while the feasible ellipse
has area
\begin{equation}
A_E(s,s+t)
=
\pi(s+t)(2st+t^2)^{1/2}/4.
\label{eq:ellipse-area-detour}
\end{equation}
These formulas put the two swept regions in comparable form, while
Figure~\ref{fig:feasible-ellipse} shows the responder-first geometry and the
decomposition $d=s+t$.

\subsection{Mapped route lengths and first-hit swept masses}

After the first choice, map each point of the searched process to the route
length it would produce. This turns the searched planar process into a random
point process on the positive half-line. For the fixed nearest defibrillator and
responder, respectively, define the defibrillator-first route length map
$\ell_{Y_1}$ and responder-first route length map $\ell_{X_1}$ by
\begin{align}
\ell_{Y_1}(x')&\eqdef\ell(x',Y_1)=S_Y+\|x'-Y_1\|,
& x'&\in\R^2,
\label{eq:ellD-map}\\
\ell_{X_1}(y')&\eqdef\ell(X_1,y')
=\|X_1-y'\|+\|y'\|,
& y'&\in\R^2.
\label{eq:ellR-map}
\end{align}
Their minima over the realized points are precisely the route lengths
$L_Y$ and $L_X$ defined in Section~\ref{sec:model}. The mean measure of either
resulting one-dimensional process has a direct meaning: it records the expected
number of searched points producing routes below a given route length. The
following lemma makes this statement precise.

\begin{lemma}[Mapped route lengths]
\label{lem:mapping}
Conditionally on the defibrillator location $Y_1$, with contact distance
$S_Y=s$, the mapped route lengths $\{\ell_{Y_1}(x):x\in X\}$ form an
inhomogeneous Poisson point process on the interval $[s,\infty)$. Its mean
measure $M_D$ gives the swept mass of the feasible disk,
\begin{equation}
M_D([s,d])=\lambda_X A_D(s,d)
=\lambda_X\pi(d-s)^2,
\qquad d\ge s.
\label{eq:mapped-mean-measure-DD}
\end{equation}
Conditionally on the responder location $X_1$, with contact distance
$S_X=s$, the mapped route lengths $\{\ell_{X_1}(y):y\in Y\}$ form an
inhomogeneous Poisson point process on the interval $[s,\infty)$. Its mean
measure $M_E$ gives the swept mass of the feasible ellipse,
\begin{equation}
M_E([s,d])=\lambda_Y A_E(s,d)
=\lambda_Y\pi d(d^2-s^2)^{1/2}/4,
\qquad d\ge s.
\label{eq:mapped-mean-measure-DR}
\end{equation}
\end{lemma}

\begin{proof}
This is an application of the Poisson mapping theorem; see
\citet[Section~2.3]{Kingman1993} or
\citet[Theorem~5.1]{LastPenrose2017}. Conditional on $Y_1$, the
responders whose mapped route lengths do not exceed $d$ are exactly those in
the feasible disk $D(Y_1,d)$, so their mean number is $\lambda_X A_D(s,d)$.
Conditional on $X_1$, the corresponding defibrillators are exactly those in
the feasible ellipse $E(X_1,d)$, with mean number $\lambda_Y A_E(s,d)$. These mean
counts vary continuously with $d$, so the mean measures have no atoms and the
mapped processes have no ties.
\end{proof}

Instead of measuring progress by route length, we can therefore measure it by
the expected number of searched points encountered. On this expected count
scale both mapped processes have unit rate, and the first point arrives after
an exponential amount of swept mass. We denote the unit-mean exponential
distribution by $\Exponential(1)$.

\begin{corollary}[Swept mass at first hit]
\label{cor:swept-area}
The defibrillator-first swept mass and responder-first swept mass satisfy
\begin{align}
\lambda_X A_D(S_Y,L_Y)
&=\lambda_X\pi(L_Y-S_Y)^2
\overset{\mathrm d}{=}\Exponential(1),
\label{eq:disk-swept-area}\\
\lambda_Y A_E(S_X,L_X)
&=\lambda_Y\pi L_X
(L_X^2-S_X^2)^{1/2}/4
\overset{\mathrm d}{=}\Exponential(1).
\label{eq:ellipse-swept-area}
\end{align}
Each distributional identity holds conditionally on the first selected point
and hence also unconditionally.
\end{corollary}

Indeed, conditionally on the first selected point, Lemma~\ref{lem:mapping}
gives an inhomogeneous Poisson process. Transforming each mapped process by its
mean measure in equations~\eqref{eq:mapped-mean-measure-DD} and
\eqref{eq:mapped-mean-measure-DR} produces a unit-rate Poisson process, whose
first arrival is unit-mean exponential; see
\citet[Section~4.1]{Kingman1993} or
\citet[Theorem~7.2 and Proposition~7.3]{LastPenrose2017}. These identities are
of a similar nature to the gamma-type results of \citet{MollerZuyev1996} and
\citet{Zuyev1999}, in which the content of a random region determined by
finitely many Poisson points has a gamma distribution.

Corollary~\ref{cor:swept-area} explains why both strategies remain manageable:
available string length grows one region, and the first encounter occurs after a
unit-mean exponential swept mass has accumulated. The disk gives direct
defibrillator-first calculations, whereas the ellipse gives the richer
responder-first calculations.

\section{Beta--gamma factorization and exact simulation}
\label{sec:exact-simulation}

The contact laws in expression~\eqref{eq:contact-tail} and the swept mass
identities in Corollary~\ref{cor:swept-area} give first-hit exponential
representations for both strategies. In each strategy, one exponential variable
records the contact swept mass needed to reach the point fixed first, while a
second records the swept mass needed to reach the first point in the growing
search region. These variables
also let us simulate either strategy exactly without generating either planar
point process. The defibrillator-first construction uses two ordinary Poisson
contact distances, whereas the responder-first construction uses one contact
distance and one exponential swept mass.

\begin{proposition}[First-hit exponential representations]
\label{prop:two-exponential-representations}
For the defibrillator-first strategy, define the contact swept mass $G_Y$ and
feasible disk swept mass $H_Y$ by
\begin{align}
G_Y&\eqdef\pi\lambda_Y S_Y^2,
\label{eq:GY-contact}\\
H_Y&\eqdef\lambda_X A_D(S_Y,L_Y)
=\pi\lambda_X\|X_Y-Y_1\|^2,
\label{eq:GD-HD}
\end{align}
where $X_Y$ is the selected responder. For the responder-first strategy, define the contact swept mass $G_X$ and
feasible ellipse swept mass $H_X$ by
\begin{align}
G_X&\eqdef\pi\lambda_X S_X^2,
\label{eq:GR-contact}\\
H_X&\eqdef\lambda_Y A_E(S_X,L_X)
=\lambda_Y\pi L_X
(L_X^2-S_X^2)^{1/2}/4.
\label{eq:HR-swept-mass}
\end{align}
Each pair of random variables $(G_Y,H_Y)$ and
$(G_X,H_X)$ consists of independent
$\Exponential(1)$ random variables. Moreover, the route lengths satisfy the
identities
\begin{equation}
L_Y
=
\frac{1}{\sqrt{\pi}}
\left[
\left(\frac{G_Y}{\lambda_Y}\right)^{1/2}
+\left(\frac{H_Y}{\lambda_X}\right)^{1/2}
\right],
\label{eq:LD-exponential-representation}
\end{equation}
and
\begin{equation}
L_X^2
=
\frac{1}{2\pi}
\left[
\frac{G_X}{\lambda_X}
+\left(
\frac{G_X^2}{\lambda_X^2}
+\frac{64H_X^2}{\lambda_Y^2}
\right)^{1/2}
\right].
\label{eq:LR-exponential-representation}
\end{equation}
\end{proposition}

\begin{proof}
The contact distance formula~\eqref{eq:contact-tail} shows that the random
variables $G_Y$ and $G_X$ are unit-mean exponential.
Conditionally on the defibrillator location $Y_1$, the distance
$\|X_Y-Y_1\|$ has the responder contact distribution; its law does
not depend on $Y_1$. Since the responder and defibrillator processes are
independent, the swept mass $H_Y$ is therefore unit-mean
exponential and independent of the contact swept mass $G_Y$.

For the responder-first strategy, Corollary~\ref{cor:swept-area} shows that
the feasible ellipse swept mass $H_X$ is unit-mean exponential.
Conditionally on the responder location $X_1$, its distribution is the same and
does not depend on $X_1$, so the swept masses $H_X$ and
$G_X$ are independent. Formula~\eqref{eq:LD-exponential-representation}
follows immediately from the definitions of the swept masses $G_Y$
and $H_Y$. For the second identity, set $q=L_X^2$ and square
formula~\eqref{eq:HR-swept-mass} to obtain the quadratic equation
\begin{equation}
q^2-S_X^2q-\frac{16H_X^2}{\pi^2\lambda_Y^2}=0.
\label{eq:LR-quadratic}
\end{equation}
The positive root is
\begin{equation}
q
=\frac12\left[
S_X^2+\left(S_X^4+\frac{64H_X^2}{\pi^2\lambda_Y^2}\right)^{1/2}
\right].
\label{eq:LR-positive-root}
\end{equation}
Substituting $S_X^2=G_X/(\pi\lambda_X)$ into
formula~\eqref{eq:LR-positive-root} proves
formula~\eqref{eq:LR-exponential-representation}.
\end{proof}

For each exponential pair, $(G_Y,H_Y)$ and
$(G_X,H_X)$, record its total and the fraction contributed
by its first exponential variable, $G_Y$ or $G_X$. This
splits overall size from the way that size is shared between the two exponential
variables.

\begin{corollary}[Total and fraction variables]
\label{cor:gamma-uniform-variables}
For the defibrillator-first and responder-first strategies, respectively, define
the total variables $T_Y$ and $T_X$ and the fraction variables
$U_Y$ and $U_X$ by
\begin{align}
T_Y&\eqdef G_Y+H_Y,
&
U_Y&\eqdef\frac{G_Y}{G_Y+H_Y},
\nonumber\\
T_X&\eqdef G_X+H_X,
&
U_X&\eqdef\frac{G_X}{G_X+H_X}.
\label{eq:gamma-uniform-variables}
\end{align}
Both total variables $T_Y$ and $T_X$ have the gamma
distribution $\operatorname{Gamma}(2,1)$, with shape $2$ and rate $1$, and both
fraction variables $U_Y$ and $U_X$ are uniformly distributed on the interval
$(0,1)$. In each
strategy, the total variable is independent of the corresponding fraction
variable.
\end{corollary}

\begin{proof}
This is the standard two-variable beta--gamma factorization; see, for example,
\citet[Section~9.1]{Kingman1993}. If the random variables $G$ and $H$ are
independent unit-mean exponentials, their sum $T=G+H$ has gamma distribution $\operatorname{Gamma}(2,1)$. The fraction $U=G/(G+H)$ is uniform
on the interval $(0,1)$, and the random variables $T$ and $U$ are independent.
Apply this fact to the two exponential pairs in
Proposition~\ref{prop:two-exponential-representations}.
\end{proof}

The forms of the exponential representations in
expressions~\eqref{eq:LD-exponential-representation} and
\eqref{eq:LR-exponential-representation} suggest two route functions, one for
each strategy, written in terms of the square-root density ratio $\eta$ in
definition~\eqref{eq:eta}. For a fraction parameter $u$ in the interval
$[0,1]$, define the route functions $g_Y$ and $g_X$ by
\begin{align}
g_Y(u)
&\eqdef\pi^{-1/2}\lambda_X^{-1/2}
\left((1-u)^{1/2}+\eta u^{1/2}\right),
\label{eq:gD}\\
g_X(u)
&\eqdef(2\pi)^{-1/2}\lambda_X^{-1/2}
\left[u+\left(u^2+64\eta^4(1-u)^2\right)^{1/2}\right]^{1/2}.
\label{eq:gR}
\end{align}
Both route functions carry the factor $\lambda_X^{-1/2}$, the usual
inverse-square-root dependence on responder density, while their remaining
dimensionless factors depend only on the fraction parameter $u$ and the
square-root density ratio $\eta$.

The beta--gamma factorization therefore gives exact samples from either
strategy on its own.

\begin{proposition}[Exact simulation of each strategy]
\label{prop:gamma-uniform-simulation}
Take the four simulation variables $T_Y'$, $U_Y'$,
$T_X'$ and $U_X'$ to be mutually independent. Let the two
total variables $T_Y'$ and $T_X'$ have distribution
$\operatorname{Gamma}(2,1)$, and let the two fraction variables
$U_Y'$ and $U_X'$ have distribution
$\operatorname{Uniform}(0,1)$. Then define the simulated contact distances by
\begin{equation}
\widetilde S_Y
\eqdef\pi^{-1/2}\lambda_Y^{-1/2}
(T_Y'U_Y')^{1/2},
\qquad
\widetilde S_X
\eqdef\pi^{-1/2}\lambda_X^{-1/2}
(T_X'U_X')^{1/2},
\label{eq:simulated-contact-distances}
\end{equation}
and define the simulated route lengths by
\begin{equation}
\widetilde L_Y
\eqdef(T_Y')^{1/2}
 g_Y(U_Y'),
\qquad
\widetilde L_X
\eqdef(T_X')^{1/2}
 g_X(U_X').
\label{eq:gamma-uniform-simulation}
\end{equation}
Then the simulated pairs satisfy
\begin{equation}
(\widetilde S_Y,\widetilde L_Y)
\overset{\mathrm d}{=}(S_Y,L_Y),
\qquad
(\widetilde S_X,\widetilde L_X)
\overset{\mathrm d}{=}(S_X,L_X).
\label{eq:strategy-wise-simulation}
\end{equation}
Thus either strategy can be simulated exactly without generating a planar point
process.
\end{proposition}

\begin{proof}
Corollary~\ref{cor:gamma-uniform-variables} shows that the total and fraction
variables of the model have exactly the laws used in the proposition. For
either strategy, reconstructing $G'=T'U'$ and $H'=T'(1-U')$ therefore gives a
pair with the same joint distribution as the corresponding exponential pair of the model $(G,H)$. Substituting the identities $G=TU$ and
$H=T(1-U)$ into Proposition~\ref{prop:two-exponential-representations} then
gives the stated functions of the simulation variables.
\end{proof}

\begin{remark}[Joint dependence is not reproduced]
\label{rem:joint-dependence}
The four independent simulation draws do not reproduce the joint
distribution of the route length pair $(L_Y,L_X)$ when
both strategies are applied to the same responder and defibrillator pattern. In the original model, the two strategies
select the same responder--defibrillator pair with
positive probability, and consequently
\begin{equation}
\Prob(L_Y=L_X)>0.
\label{eq:route-equality-positive}
\end{equation}
Even when the two strategy lengths are equal, their common route need not be
globally optimal. Another responder--defibrillator pair may still give a
shorter two-leg route. By contrast, the two simulated route lengths in
Proposition~\ref{prop:gamma-uniform-simulation} are independent continuous
random variables, so
\begin{equation}
\Prob(\widetilde L_Y=\widetilde L_X)=0.
\label{eq:simulated-route-equality-zero}
\end{equation}
Thus the independent simulations reproduce each strategy exactly but lose the
dependence created by the common responder and defibrillator pattern.
\end{remark}

Having separated exact simulation from the joint dependence, we can now use
the same beta--gamma factorization to obtain short formulas for all positive
route length moments.

\begin{corollary}[Moment formulas from the beta--gamma factorization]
\label{cor:gamma-uniform-moments}
For every positive real exponent $p$, the route length moments are
\begin{align}
\E[L_Y^p]
&=\Gamma(2+p/2)
\int_0^1 g_Y(u)^p\,du,
\label{eq:LD-gamma-uniform-moments}\\
\E[L_X^p]
&=\Gamma(2+p/2)
\int_0^1 g_X(u)^p\,du,
\label{eq:LR-gamma-uniform-moments}
\end{align}
where the symbol $\Gamma$ denotes the gamma function.
\end{corollary}

\begin{proof}
By Proposition~\ref{prop:gamma-uniform-simulation}, each route length has the
same distribution as $T^{1/2}g(U)$ for the corresponding route function,
where the random variables $T$ and $U$ are independent, with
$T\sim\operatorname{Gamma}(2,1)$ and $U\sim\operatorname{Uniform}(0,1)$.
Consequently, $\E[L^p]=\E[T^{p/2}]\,\E[g(U)^p]$ for the corresponding route.
Since $\E[T^{p/2}]=\Gamma(2+p/2)$, integration over the uniform variable gives
formulas~\eqref{eq:LD-gamma-uniform-moments} and
\eqref{eq:LR-gamma-uniform-moments}.
\end{proof}

Corollary~\ref{cor:gamma-uniform-moments} gives every positive moment of
either route length as a single integral. The next two sections derive the
route length distributions and the explicit means from the first-hit
representations in Proposition~\ref{prop:two-exponential-representations}, and
Section~\ref{sec:moments} then treats the detour moments
when defibrillators are dense relative to responders.

\section{Defibrillator-first strategy}
\label{sec:defibrillator-first}

The first-hit representation in
Proposition~\ref{prop:two-exponential-representations} shows that the defibrillator-first route is the sum of two independent Poisson
contact distances. Let the contact distance $S_X'$ be an independent copy of
the responder contact distance $S_X$, independent also of the defibrillator
contact distance $S_Y$. Then the defibrillator-first route length satisfies
\begin{equation}
L_Y\overset{\mathrm d}{=}S_Y+S_X'.
\label{eq:DD-rayleigh-sum}
\end{equation}
This representation gives both the distribution and the moments directly. It
also shows that the distribution of route length $L_Y$ is unchanged when the
spatial mean densities $\lambda_Y$ and $\lambda_X$ are interchanged.

The next result gives the tail distribution of the sum of two independent
Rayleigh variables. We are not aware of a closed form for this distribution
in the literature.

\begin{proposition}[Distribution of the defibrillator-first route length]
\label{prop:DD-distribution}
For a route length threshold $d\ge0$, the tail distribution of the
defibrillator-first route length is
\begin{equation}
\Prob(L_Y>d)
=e^{-\pi\lambda_Yd^2}
+\int_0^d2\pi\lambda_Yr
 e^{-\pi\lambda_Yr^2-\pi\lambda_X(d-r)^2}\,dr.
\label{eq:DD-tail}
\end{equation}
Equivalently, its tail distribution has the closed form
\begin{align}
\Prob(L_Y>d)
={}&\frac{\lambda_X}{\lambda_X+\lambda_Y}e^{-\pi\lambda_Yd^2}
+\frac{\lambda_Y}{\lambda_X+\lambda_Y}e^{-\pi\lambda_Xd^2}\notag\\
&+\frac{\pi\lambda_X\lambda_Yd}{(\lambda_X+\lambda_Y)^{3/2}}
 e^{-\pi\lambda_X\lambda_Yd^2/(\lambda_X+\lambda_Y)}\notag\\
&\quad\times\left[
\operatorname{erf}\!\left(
\frac{\sqrt{\pi}\lambda_Yd}{\sqrt{\lambda_X+\lambda_Y}}
\right)
+\operatorname{erf}\!\left(
\frac{\sqrt{\pi}\lambda_Xd}{\sqrt{\lambda_X+\lambda_Y}}
\right)\right],
\label{eq:DD-tail-closed}
\end{align}
where the error function $\operatorname{erf}$ is defined by
\[
\operatorname{erf}(z)\eqdef\frac{2}{\sqrt{\pi}}\int_0^z e^{-u^2}\,du.
\]
\end{proposition}

\begin{proof}
Condition on contact distance $S_Y=r$ in the sum representation
\eqref{eq:DD-rayleigh-sum}. If the distance $r$ exceeds $d$, the route already
exceeds the threshold, whereas for distances $0\le r\le d$ independence gives
\(
\Prob(S_X'>d-r)=e^{-\pi\lambda_X(d-r)^2}
\).
Using the contact distance density of $S_Y$, derived from the tail distribution
in formula~\eqref{eq:contact-tail}, gives formula~\eqref{eq:DD-tail}.
Completing the square in the integral gives
formula~\eqref{eq:DD-tail-closed}.
\end{proof}

The next result gives the moments of the route length explicitly. We write the variance of a route length $L$ as $\Var(L)$.

\begin{proposition}[Moments of the defibrillator-first route length]
\label{prop:DD-moments}
For every positive integer moment order $k$, the route length moment is
\begin{equation}
\E[L_Y^k]
=\frac{1}{\pi^{k/2}}
\sum_{j=0}^k\binom{k}{j}
\Gamma\!\left(1+\frac j2\right)
\Gamma\!\left(1+\frac{k-j}{2}\right)
\lambda_Y^{-j/2}\lambda_X^{-(k-j)/2}.
\label{eq:DD-moments}
\end{equation}
In particular, its mean and variance are
\begin{align}
\E[L_Y]
&=\frac{1}{2\sqrt{\lambda_Y}}+\frac{1}{2\sqrt{\lambda_X}},
\label{eq:DD-mean}\\
\Var(L_Y)
&=\frac{4-\pi}{4\pi}
\left(\frac{1}{\lambda_Y}+\frac{1}{\lambda_X}\right).
\label{eq:DD-variance}
\end{align}
\end{proposition}

\begin{proof}
Expand the independent sum in formula~\eqref{eq:DD-rayleigh-sum}. A planar
Poisson contact distance $S$ at density $\lambda$ satisfies
\(
\E[S^p]=\Gamma(1+p/2)/(\pi\lambda)^{p/2}
\), as follows directly from formula~\eqref{eq:contact-tail}. The binomial
theorem therefore gives formula~\eqref{eq:DD-moments}. Taking moment orders
$k=1$ and $k=2$, and subtracting the square of the mean, gives
formulas~\eqref{eq:DD-mean} and \eqref{eq:DD-variance}.
\end{proof}

Thus the defibrillator-first route length is completely described by two
independent contact distances. We now turn to the responder-first strategy,
where the ellipse geometry remains essential.

\section{Responder-first strategy}
\label{sec:responder-first}

\subsection{Route length distribution}
\label{sec:responder-first-distribution}

For the responder-first strategy, the first-hit representation in
Proposition~\ref{prop:two-exponential-representations} gives the conditional
first-hit law in one step.

\begin{lemma}[Responder-first conditional first-hit law]
\label{lem:DR-void-representation}
Conditionally on the contact distance $S_X=s$, the responder-first route length satisfies
\begin{equation}
\Prob(L_X>d\mid S_X=s)
=
\begin{cases}
1, & d<s,\\[3pt]
\exp[-\lambda_Y A_E(s,d)], & d\ge s,
\end{cases}
\label{eq:conditional-DR-tail}
\end{equation}
where $A_E(s,d)$ is the feasible ellipse area in
formula~\eqref{eq:ellipse-area}.
\end{lemma}

\begin{proof}
When $d<s$, the responder-first route length $L_X$ necessarily exceeds $d$.
For $d\ge s$, the area
$A_E(s,d)$ increases with $d$, and equation~\eqref{eq:HR-swept-mass} gives
the event identity
\begin{equation}
\{L_X>d\}
=
\{H_X>\lambda_Y A_E(s,d)\}.
\label{eq:RF-tail-event}
\end{equation}
This identity holds conditionally on $S_X=s$. The feasible ellipse swept mass $H_X$
is unit-mean exponential and independent of $S_X$, which gives
formula~\eqref{eq:conditional-DR-tail}.
\end{proof}

In the defibrillator-first case, the disk area depends only on the extra string
length $d-s$. By contrast, in the responder-first case the ellipse area depends
on both this extra string length and the initial responder distance $s$.
The unconditional route length distribution is therefore obtained by averaging
over the contact distance $S_X$. This dependence on $s$ also breaks the
symmetry under interchange of the spatial mean densities $\lambda_X$ and
$\lambda_Y$ that holds for the defibrillator-first route, as noted in
Section~\ref{sec:defibrillator-first}.

The next result gives the tail distribution of the responder-first route length
$L_X$ in closed form through the imaginary error function
$\operatorname{erfi}$. We are likewise not aware of this distribution in the
literature.

\begin{proposition}[Distribution of the responder-first route length]
\label{prop:closed-form}
For a route length threshold $d\ge0$, the tail distribution of the responder-first
route length has the
integral representation
\begin{equation}
\Prob(L_X>d)
=
\int_0^d
2\pi\lambda_Xs
\exp\!\left[-\pi\lambda_Xs^2
-\frac{\pi\lambda_Y}{4}d(d^2-s^2)^{1/2}\right]ds
+e^{-\pi\lambda_Xd^2}.
\label{eq:DR-tail-integral}
\end{equation}
Equivalently, the tail distribution has the closed form
\begin{equation}
\begin{aligned}
\Prob(L_X>d)
={}&e^{-\pi\lambda_Yd^2/4}
+\frac{\pi\lambda_Yd}{8\sqrt{\lambda_X}}
\exp\!\left[-\pi d^2\left(\lambda_X
+\frac{\lambda_Y^2}{64\lambda_X}\right)\right] \\
&\quad\times\left[
\operatorname{erfi}\!\left(
\frac{\sqrt{\pi}\,d(8\lambda_X-\lambda_Y)}{8\sqrt{\lambda_X}}
\right)
+\operatorname{erfi}\!\left(
\frac{\sqrt{\pi}\,\lambda_Yd}{8\sqrt{\lambda_X}}
\right)
\right],
\end{aligned}
\label{eq:DR-closed}
\end{equation}
where the special function $\operatorname{erfi}$ is defined by
\[
\operatorname{erfi}(z)\eqdef\frac{2}{\sqrt{\pi}}\int_0^z e^{u^2}\,du.
\]
\end{proposition}

\begin{proof}
First, average Lemma~\ref{lem:DR-void-representation} over the contact distance
$S_X$. Differentiating the tail distribution in
expression~\eqref{eq:contact-tail} then gives the density
$2\pi\lambda_Xs e^{-\pi\lambda_Xs^2}$, while the contribution from responder
distances larger than $d$ is $\Prob(S_X>d)=e^{-\pi\lambda_Xd^2}$. Together,
these terms give expression~\eqref{eq:DR-tail-integral}. For this calculation,
put
\[
a\eqdef\pi\lambda_X,
\qquad
b\eqdef-\frac{\pi\lambda_Yd}{4}.
\]
In the integral over $0<s<d$, put $v=(d^2-s^2)^{1/2}$. Since
$s\,ds=-v\,dv$, the integral becomes
\begin{equation}
\int_0^d 2as e^{-as^2+b(d^2-s^2)^{1/2}}\,ds
=
2ae^{-ad^2}\int_0^d v e^{av^2+bv}\,dv.
\label{eq:DR-erfi-substitution}
\end{equation}
Then the identity
\begin{equation}
v e^{av^2+bv}
=
\frac{1}{2a}\frac{d}{dv}e^{av^2+bv}
-\frac{b}{2a}e^{av^2+bv}
\label{eq:DR-erfi-decomposition}
\end{equation}
reduces the calculation to a Gaussian integral after completing the square.
Adding the contribution $\Prob(S_X>d)=e^{-ad^2}$ and substituting for
$a$ and $b$ yields expression~\eqref{eq:DR-closed}.
\end{proof}

\subsection{Mean route length and strategy comparison}
\label{sec:mean}

To measure the extra travel created by fetching a defibrillator, define the
responder-first detour $\Delta_X$ by
\begin{equation}
\Delta_X\eqdef L_X-\|X_1\|=L_X-S_X.
\label{eq:responder-first-detour}
\end{equation}
Its mean is the difference $\E[L_X]-\E[S_X]$, where the mean route length is the
integral of the tail distribution in Proposition~\ref{prop:closed-form}, and
this reduces the mean detour to a one-dimensional integral.

\begin{lemma}[Responder-first mean reduction]
\label{lem:one-dimensional-reduction}
The expected responder-first detour is the one-dimensional integral
\begin{equation}
\E[\Delta_X]
=
\frac{\lambda_X\lambda_Y^{-3/2}}{2}
\int_0^1
\frac{v\,dv}
{\left(v/4+\eta^2(1-v^2)\right)^{3/2}},
\label{eq:profile}
\end{equation}
where $\eta=\sqrt{\lambda_X/\lambda_Y}$ is the square-root density ratio.
\end{lemma}

\begin{proof}
The mean of a nonnegative random variable is the integral of its tail
distribution, so integrating expression~\eqref{eq:DR-tail-integral} over the
route length threshold, which we now write as $\ell$, gives the mean route
length $\E[L_X]$. The term $e^{-\pi\lambda_X\ell^2}$ is the tail distribution of the contact distance $S_X$
and contributes its mean $\E[S_X]$. The remaining term is therefore the mean
detour:
\begin{equation}
\E[\Delta_X]
=
2\pi\lambda_X
\int_0^\infty\int_0^\ell
s\exp\!\left[-\pi\lambda_Xs^2-\lambda_Y A_E(s,\ell)\right]ds\,d\ell.
\label{eq:mean-double}
\end{equation}
In the inner integral, substitute $s=\ell\sin\phi$ with
$0\le\phi\le\pi/2$, so that $ds=\ell\cos\phi\,d\phi$. After the substitution,
the ellipse area is
\begin{equation}
A_E(\ell\sin\phi,\ell)=\frac{\pi}{4}\ell^2\cos\phi.
\label{eq:mean-ellipse-area-polar}
\end{equation}
All terms are nonnegative, so Tonelli's theorem allows us to integrate over
the threshold $\ell$ first, and formula~\eqref{eq:mean-double} becomes
\begin{equation}
\E[\Delta_X]
=
2\pi\lambda_X
\int_0^{\pi/2}\!\sin\phi\cos\phi
\int_0^\infty \ell^2
\exp\!\left[-\pi \ell^2
\left(\lambda_X\sin^2\phi+\frac{\lambda_Y}{4}\cos\phi\right)\right]
\,d\ell\,d\phi.
\label{eq:mean-double-polar}
\end{equation}
The inner Gaussian integral is
\begin{equation}
\int_0^\infty \ell^2
\exp\!\left[-\pi \ell^2
\left(\lambda_X\sin^2\phi+\frac{\lambda_Y}{4}\cos\phi\right)\right]\,d\ell
=
\frac{1}{4\pi
\left(\lambda_X\sin^2\phi+\lambda_Y\cos\phi/4\right)^{3/2}}.
\label{eq:mean-gaussian-integral}
\end{equation}
Factoring out $\lambda_Y^{3/2}$ and setting $v=\cos\phi$ gives
formula~\eqref{eq:profile}.
\end{proof}

The one-dimensional integral in expression~\eqref{eq:profile} can then be
evaluated in closed form.

\begin{theorem}[Exact responder-first mean detour]
\label{thm:mean}
For all positive spatial mean densities $\lambda_X$ and $\lambda_Y$, with
square-root density ratio $\eta$, the expected responder-first detour is
\begin{equation}
\E[\Delta_X]
=
\frac{8\lambda_X\lambda_Y^{-3/2}}
{1+4\eta+8\eta^2}.
\label{eq:exact-mean}
\end{equation}
Equivalently, the ratio of the expected route length to the expected direct
nearest responder distance is
\begin{equation}
\frac{\E[L_X]}{\E[S_X]}
=
1+\frac{16\eta^3}{1+4\eta+8\eta^2}.
\label{eq:mean-ratio}
\end{equation}
\end{theorem}

\begin{proof}
Direct differentiation gives
\begin{equation}
\frac{d}{dv}\left[
\frac{32}{1+64\eta^4}
\frac{v/4+2\eta^2}
{\left(v/4+\eta^2(1-v^2)\right)^{1/2}}
\right]
=
\frac{v}{\left(v/4+\eta^2(1-v^2)\right)^{3/2}}.
\label{eq:profile-primitive}
\end{equation}
Evaluating the expression in brackets at the endpoints $0$ and $1$ therefore gives
\begin{equation}
\int_0^1
\frac{v\,dv}
{\left(v/4+\eta^2(1-v^2)\right)^{3/2}}
=
\frac{16}{1+4\eta+8\eta^2},
\label{eq:profile-evaluation}
\end{equation}
where
$1+64\eta^4=(1-4\eta+8\eta^2)(1+4\eta+8\eta^2)$.
Substitution in expression~\eqref{eq:profile} gives
expression~\eqref{eq:exact-mean}, and division by
$\E[S_X]=1/(2\sqrt{\lambda_X})$ gives expression~\eqref{eq:mean-ratio}.
\end{proof}

Adding the mean contact distance $\E[S_X]=1/(2\sqrt{\lambda_X})$ gives the
exact responder-first mean route length
\begin{equation}
\E[L_X]
=\frac{1}{\sqrt{\lambda_X}}
\left(\frac12+\frac{8\eta^3}{1+4\eta+8\eta^2}\right).
\label{eq:DR-mean}
\end{equation}
The defibrillator-first mean route length in formula~\eqref{eq:DD-mean} is
$\E[L_Y]=(1+\eta)/(2\sqrt{\lambda_X})$, so the two exact means can now be
compared directly.

\begin{corollary}[Which strategy has the smaller mean route length?]
\label{cor:strategy-crossover}
The mean route lengths are equal precisely when the square-root density ratio
$\eta$ equals the critical ratio $\eta_c$, where
\begin{equation}
\eta_c\eqdef\frac{1+\sqrt{3}}{4}.
\label{eq:eta-critical}
\end{equation}
The responder-first strategy has the smaller mean when the square-root density
ratio lies below the critical ratio $\eta_c$. The defibrillator-first strategy
has the smaller mean when the square-root density ratio lies above it.
\end{corollary}

\begin{proof}
Equating formulas~\eqref{eq:DD-mean} and \eqref{eq:DR-mean}, multiplying by
$\sqrt{\lambda_X}$, and cancelling the common term $1/2$ gives
$8\eta^2-4\eta-1=0$. Its unique positive root is
$(1+\sqrt{3})/4$, and the sign of the same quadratic gives the ordering.
\end{proof}

\begin{figure}[H]
\centering
\begin{tikzpicture}
\begin{axis}[
  width=13.2cm,
  height=7.2cm,
  xmode=log,
  log basis x=2,
  xmin=0.125, xmax=2.5,
  ymin=0.4, ymax=2.7,
  xlabel={square-root density ratio $\eta$},
  ylabel={mean route length},
  xtick={0.125,0.25,0.5,1,2},
  xticklabels={0.125,0.25,0.5,1,2},
  ytick={0.5,1.0,1.5,2.0,2.5},
  grid=major,
  major grid style={draw=gray!30},
  tick align=outside,
  tick pos=left,
  legend style={font=\small, draw=none, fill=none, at={(0.03,0.97)}, anchor=north west},
  legend cell align=left,
  domain=0.125:2.5,
  samples=200,
]
\addplot[RoyalBlue, line width=1.1pt]
  {0.5*(1+x)};
\addlegendentry{defibrillator-first, $\E[L_Y]$}
\addplot[BurntOrange, dashed, line width=1.1pt]
  {0.5+8*x^3/(1+4*x+8*x^2)};
\addlegendentry{responder-first, $\E[L_X]$}
\draw[gray!70, densely dotted, line width=0.9pt]
  (axis cs:0.6830127,0.4) -- (axis cs:0.6830127,0.8415064);
\node[circle, draw=black, fill=white, inner sep=1.7pt, line width=0.8pt]
  at (axis cs:0.6830127,0.8415064) {};
\node[anchor=north west, font=\small] at (axis cs:0.6830127,0.62) {$\eta_c$};
\end{axis}
\end{tikzpicture}
\caption{The two exact mean route lengths as functions of the square-root
density ratio $\eta=\sqrt{\lambda_X/\lambda_Y}$, with the responder density
fixed at $\lambda_X=1$, so that increasing $\eta$ makes defibrillators
scarcer. The solid curve is the defibrillator-first mean in
formula~\eqref{eq:DD-mean} and the dashed curve is the responder-first mean in
formula~\eqref{eq:DR-mean}. The two means are equal at the critical ratio
$\eta_c=(1+\sqrt{3})/4\approx0.683$, marked by the open circle, and both tend
to the mean nearest responder distance $1/2$ as $\eta\to0$.}
\label{fig:mean-comparison}
\end{figure}
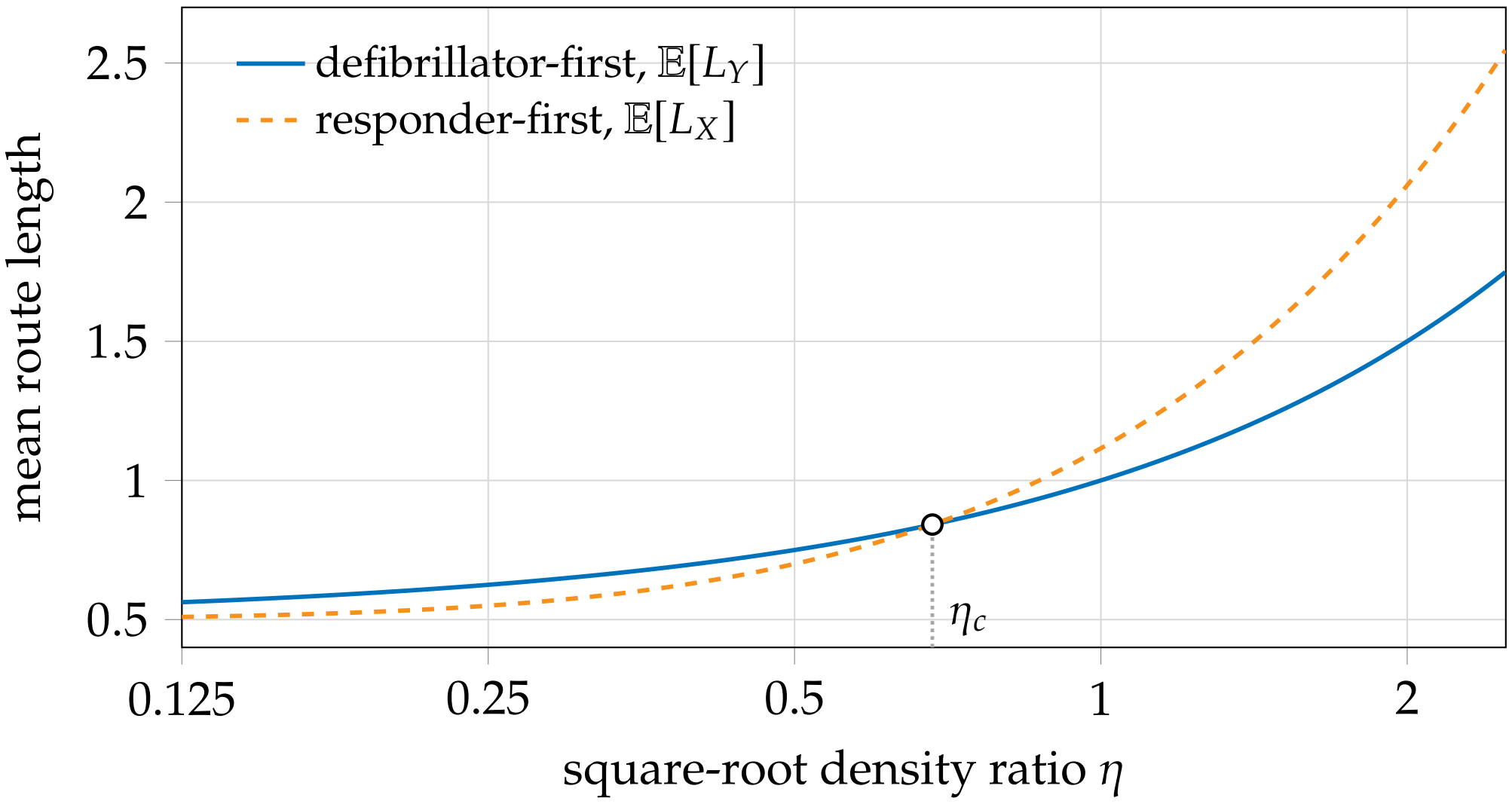

In terms of the densities, $\eta_c^2=(2+\sqrt{3})/8$, so the responder-first
strategy has the smaller mean when
$\lambda_X/\lambda_Y<(2+\sqrt{3})/8\approx0.4665$, and the
defibrillator-first strategy when this ratio is larger.
The crossover is therefore not determined merely by which population is
scarcer. Figure~\ref{fig:mean-comparison} shows this crossover: for small ratios
$\eta$ both mean route lengths $\E[L_Y]$ and $\E[L_X]$ are close to the mean
nearest responder distance $\E[S_X]=1/(2\sqrt{\lambda_X})$, with the
responder-first mean $\E[L_X]$ slightly the smaller, whereas beyond the
critical ratio $\eta_c$ the responder-first mean $\E[L_X]$ grows about twice
as fast as the defibrillator-first mean $\E[L_Y]$.

% Source: the two exact mean route lengths, plotted from their closed forms.

The extreme regimes make the comparison especially clear. When defibrillators
are abundant, the strategy with the smaller mean fixes the much scarcer
responder population first and then searches over defibrillators. When
responders are abundant, it instead fixes the much scarcer defibrillator
population first and searches over responders.

For comparison, the exact mean detour formula~\eqref{eq:exact-mean} also
covers the responder-rich regime. When responders become abundant relative to
defibrillators, the density ratio $\lambda_X/\lambda_Y$ tends to infinity, or
equivalently $\eta\to\infty$, and
\[
\frac{\E[\Delta_X]}{\lambda_Y^{-1/2}}
=
\frac{8\eta^2}{1+4\eta+8\eta^2}
\longrightarrow 1.
\]
Thus the mean detour $\E[\Delta_X]$ is asymptotic to
$\lambda_Y^{-1/2}$. In this regime the nearest responder lies much closer to
the victim than a nearby defibrillator typically does, so the route is
asymptotically the out-and-back journey to the defibrillator nearest in
Euclidean distance.

\section{Detours in a dense defibrillator network}
\label{sec:moments}

The two strategies react differently when defibrillators are dense relative
to responders, that is, when $\lambda_X/\lambda_Y$ is small. Before taking
this density limit, we record an exact planar fact for the defibrillator-first
strategy: in the triangle formed by the victim, the nearest defibrillator and
its nearest responder, all three side lengths have Rayleigh distributions,
with different density parameters. We then turn to the responder-first
strategy, whose different behaviour in this regime is explained by
thin ellipse geometry.

\subsection{Three Rayleigh sides for the defibrillator-first strategy}

The length of a planar vector whose coordinates are independent zero-mean
normal variables with the same variance has a Rayleigh distribution. The next
lemma records the two-vector case needed here. Recall that
$\operatorname{Rayleigh}(\lambda)$ denotes the Rayleigh distribution with tail
distribution $e^{-\pi\lambda r^2}$.

\begin{lemma}[Rayleigh lengths under Gaussian vector addition]
\label{lem:rayleigh-vector-addition}
Let $V_1$ and $V_2$ be independent planar vectors. For each vector $V_i$,
suppose its probability density $f_{V_i}$ is
\begin{equation}
f_{V_i}(v)
=
\lambda_i e^{-\pi\lambda_i\|v\|^2},
\qquad v\in\R^2,
\label{eq:rayleigh-vector-density}
\end{equation}
for a positive parameter $\lambda_i$. Then the vector sum $V_1+V_2$ has a
probability density of the same form, with density parameter
\begin{equation}
\left(\frac{1}{\lambda_1}+\frac{1}{\lambda_2}\right)^{-1}.
\label{eq:rayleigh-vector-sum-parameter}
\end{equation}
Consequently, the lengths $\|V_1\|$ and $\|V_2\|$ have the
$\operatorname{Rayleigh}(\lambda_1)$ and $\operatorname{Rayleigh}(\lambda_2)$
distributions, and the length $\|V_1+V_2\|$ has the Rayleigh distribution
with the density parameter in
expression~\eqref{eq:rayleigh-vector-sum-parameter}.
\end{lemma}

\begin{proof}
For each vector $V_i$, the two coordinates are independent zero-mean normal
variables with variance $1/(2\pi\lambda_i)$. The corresponding coordinates of
$V_1+V_2$ are therefore independent zero-mean normal variables with common
variance
\[
\frac{1}{2\pi\lambda_1}+\frac{1}{2\pi\lambda_2}.
\]
This gives the density parameter in
expression~\eqref{eq:rayleigh-vector-sum-parameter}. Finally, a vector with
a density of the form~\eqref{eq:rayleigh-vector-density} with parameter
$\lambda$ has length greater than $r$ with probability
$\int_r^\infty 2\pi\lambda\rho\,e^{-\pi\lambda\rho^2}\,d\rho
=e^{-\pi\lambda r^2}$, where the angle has been integrated out in polar
coordinates, so the three lengths have the stated Rayleigh distributions.
\end{proof}

The Poisson nearest point displacements in this paper have exactly the
Gaussian form in expression~\eqref{eq:rayleigh-vector-density}. For a
homogeneous planar Poisson point process of density $\lambda$, the contact law
in expression~\eqref{eq:contact-tail} gives the radius, while isotropy makes
the direction uniform and independent of the radius. Hence the displacement
from a fixed location to its nearest point is a zero-mean isotropic Gaussian
vector, whose length has the $\operatorname{Rayleigh}(\lambda)$ distribution.

\begin{figure}[H]
\centering
\begin{tikzpicture}[
  x=1.18cm,y=1.18cm,
  responder/.style={circle,fill=black,inner sep=1.8pt},
  defib/.style={rectangle,draw=black,fill=white,inner sep=2.0pt,line width=0.7pt},
  victim/.style={circle,draw=black,fill=white,inner sep=1.4pt,line width=0.75pt},
  route/.style={black,line width=1.05pt},
  direct/.style={gray!75,line width=0.9pt,dashed}
]
\node[victim] (o) at (-2.35,0) {};
\node[defib] (y) at (0,1.55) {};
\node[responder] (x) at (2.35,0) {};

\draw[route] (o)--(y);
\draw[route] (y)--(x);
\draw[direct] (o)--(x);

\node[below left] at (o) {$o$};
\node[above] at (y) {$Y_1$};
\node[below right] at (x) {$X_Y$};

\path (o)--node[midway,sloped,above=4pt]
  {$\operatorname{Rayleigh}(\lambda_Y)$}(y);
\path (y)--node[midway,sloped,above=4pt]
  {$\operatorname{Rayleigh}(\lambda_X)$}(x);
\path (o)--node[midway,below=5pt]
  {$\operatorname{Rayleigh}\!\left(
     \frac{\lambda_X\lambda_Y}{\lambda_X+\lambda_Y}
   \right)$}(x);
\end{tikzpicture}
\caption{The defibrillator-first triangle. Each side length has a Rayleigh law
with the planar Poisson contact parameter shown. The two solid route leg lengths are
independent; the dashed direct side is not an independent third Rayleigh
variable. In particular, the direct
distance $\|X_Y\|$ is not distributed as the nearest responder
distance $S_X=\|X_1\|$.}
\label{fig:rayleigh-triangle}
\end{figure}
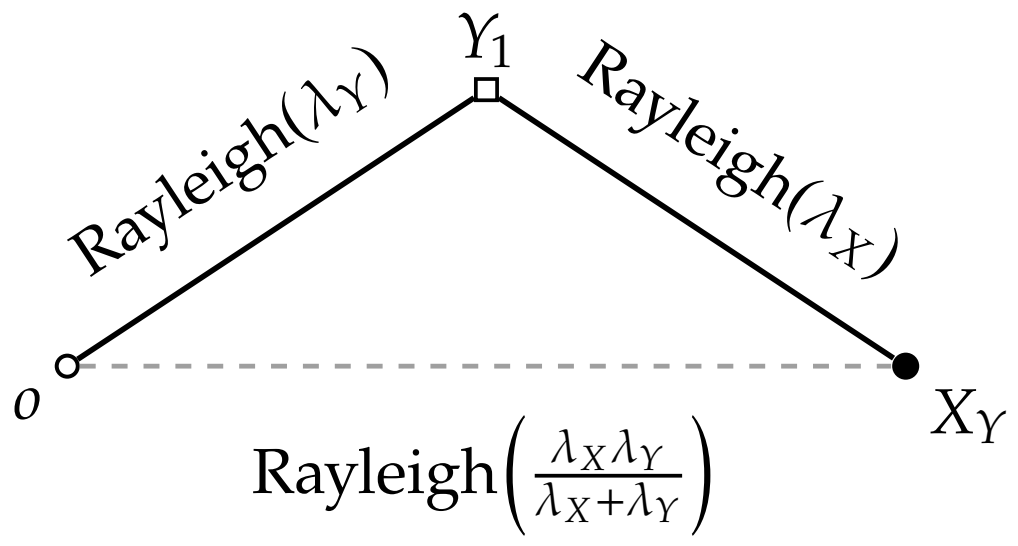

Using the notation summarized in Table~\ref{tab:strategies}, $Y_1$ is the
nearest defibrillator, with contact distance $S_Y=\|Y_1\|$, and $X_Y$ is the
responder nearest to $Y_1$. The two route leg displacement vectors are
independent Gaussian vectors with Rayleigh distributed lengths, and their
vector sum is the direct responder vector. Figure~\ref{fig:rayleigh-triangle}
shows the three resulting side lengths.

Define the defibrillator-first detour $\Delta_Y$ as the extra distance
travelled by the selected responder,
\begin{equation}
\Delta_Y\eqdef L_Y-\|X_Y\|.
\label{eq:defibrillator-first-detour}
\end{equation}

\begin{proposition}[Three Rayleigh sides and exact mean detour]
\label{prop:defibrillator-first-detour-mean}
For every distance $r\geq0$, the three side lengths in the
defibrillator-first triangle satisfy
\begin{align}
\Prob(S_Y>r)
&=e^{-\pi\lambda_Yr^2},
\label{eq:rayleigh-side-defibrillator}\\
\Prob(\|X_Y-Y_1\|>r)
&=e^{-\pi\lambda_Xr^2},
\label{eq:rayleigh-side-pickup}\\
\Prob(\|X_Y\|>r)
&=
\exp\!\left[
-\pi\frac{\lambda_X\lambda_Y}{\lambda_X+\lambda_Y}r^2
\right].
\label{eq:rayleigh-side-direct}
\end{align}
The first two side lengths are independent. The direct side is not an
independent third Rayleigh variable: it is the length of the vector sum of the
two route leg displacements. The exact mean defibrillator-first detour is
\begin{equation}
\begin{aligned}
\E[\Delta_Y]
&=
\frac12\left(
\frac{1}{\sqrt{\lambda_Y}}
+\frac{1}{\sqrt{\lambda_X}}
-\sqrt{\frac{1}{\lambda_Y}+\frac{1}{\lambda_X}}
\right)\\
&=
\frac{1+\eta-\sqrt{1+\eta^2}}{2\sqrt{\lambda_X}}.
\end{aligned}
\label{eq:DF-detour-mean-exact}
\end{equation}
In particular, for fixed responder density $\lambda_X$,
\begin{equation}
\E[\Delta_Y]
\sim
\frac{1}{2\sqrt{\lambda_Y}},
\qquad \lambda_Y\to\infty.
\label{eq:DF-detour-mean-asymptotic}
\end{equation}
\end{proposition}

\begin{proof}
The first two distributions follow from the planar Poisson contact law, and
the corresponding vectors $Y_1$ and $X_Y-Y_1$ are independent. Since
$X_Y=Y_1+(X_Y-Y_1)$, Lemma~\ref{lem:rayleigh-vector-addition} gives the
distribution of the direct side.

The three Rayleigh means are therefore
\[
\E[S_Y]=\frac{1}{2\sqrt{\lambda_Y}},
\qquad
\E[\|X_Y-Y_1\|]=\frac{1}{2\sqrt{\lambda_X}},
\qquad
\E[\|X_Y\|]
=
\frac12\sqrt{\frac{1}{\lambda_Y}+\frac{1}{\lambda_X}}.
\]
Subtracting the third mean from the sum of the first two gives
formula~\eqref{eq:DF-detour-mean-exact}. Finally,
$\eta\to0$ as $\lambda_Y\to\infty$ with $\lambda_X$ fixed, and
\[
1+\eta-\sqrt{1+\eta^2}\sim\eta.
\]
This gives formula~\eqref{eq:DF-detour-mean-asymptotic}.
\end{proof}

The three means displayed in the proof satisfy Pythagoras' theorem,
$(\E[\|X_Y\|])^2=(\E[S_Y])^2+(\E[\|X_Y-Y_1\|])^2$, so the mean side lengths form a
right-angled triangle with the direct side as hypotenuse, although the random
triangle itself is not right-angled, and the mean detour in
formula~\eqref{eq:DF-detour-mean-exact} is the amount by which the two
shorter sides of that right-angled triangle together exceed its hypotenuse.

\subsection{The thin ellipse geometry of responder-first detours}

The responder-first detour $\Delta_X=L_X-S_X$, the extra distance beyond the
nearest responder contact distance $S_X$, behaves differently from the
defibrillator-first detour in formula~\eqref{eq:DF-detour-mean-asymptotic}.
In the dense defibrillator limit, where the square-root density ratio
$\eta=\sqrt{\lambda_X/\lambda_Y}$ tends to zero, the exact mean
formula~\eqref{eq:exact-mean} gives
\begin{equation}
\E[\Delta_X]
\sim
8\lambda_X\lambda_Y^{-3/2}.
\label{eq:main-asymptotic}
\end{equation}
In the plane, distances between neighbouring points ordinarily scale as the
inverse square root of the density. Here the responder-first mean instead decays as
$\lambda_Y^{-3/2}$, and the thin ellipse explains the extra factor of
$\lambda_Y^{-1}$.

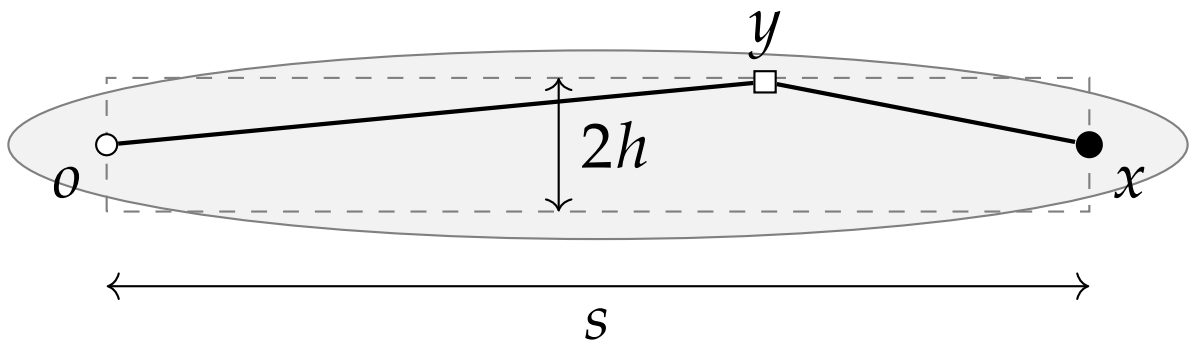
\begin{figure}[H]
\centering
\begin{tikzpicture}[x=1.30cm,y=1.30cm,
  responder/.style={circle,fill=black,inner sep=1.8pt},
  defib/.style={rectangle,draw=black,fill=white,inner sep=2.0pt},
  victim/.style={circle,draw=black,fill=white,inner sep=1.4pt}]
  \fill[gray!10] (0,0) ellipse (3.0 and 0.48);
  \draw[gray] (0,0) ellipse (3.0 and 0.48);
  \draw[dashed,gray] (-2.5,-0.34) rectangle (2.5,0.34);
  \node[victim] (o) at (-2.5,0) {};
  \node[below left] at (o) {$o$};
  \node[responder] (x) at (2.5,0) {};
  \node[below right] at (x) {$x$};
  \node[defib] (y) at (0.85,0.32) {};
  \node[above] at (y) {$y$};
  \draw[thick] (x)--(y)--(o);
  \draw[<->] (-2.5,-0.72)--(2.5,-0.72);
  \node[below] at (0,-0.72) {$s$};
  \draw[<->] (-0.20,-0.34)--(-0.20,0.34);
  \node[right] at (-0.20,0.00) {$2h$};
\end{tikzpicture}
\caption{Geometry behind the responder-first detour when the defibrillator
density is high. The dashed rectangle is a corridor approximation of
half-width $h$ around the direct segment of length $s$, with area about
$2sh$. When $\lambda_Y$ is large, the nearest defibrillator has transverse
distance $h$ of order $(\lambda_Ys)^{-1}$. A defibrillator displaced by this
distance adds about $2h^2/s$ to the route length. The actual feasible region
is the thin ellipse $E(x,s+t)$.}
\label{fig:thin-ellipse}
\end{figure}

For a fixed responder contact distance $s>0$ and a small detour $t>0$, the
feasible ellipse area given by formula~\eqref{eq:ellipse-area-detour} has the
expansion
\begin{equation}
A_E(s,s+t)
=
\frac{\pi\sqrt{2}}{4}s^{3/2}t^{1/2}
\left(1+O(t/s)\right),
\qquad t\downarrow0.
\label{eq:small-detour-area}
\end{equation}
At high defibrillator density, only a narrow corridor around the direct
responder--victim segment matters. A corridor of half-width $h$ and length $s$
has area of order $sh$, so its nearest defibrillator lies at transverse
distance of order $(\lambda_Ys)^{-1}$. This sideways displacement adds only
second-order distance, of order $h^2/s$. For a fixed responder distance $s$,
the detour is therefore of order $\lambda_Y^{-2}s^{-3}$.
Figure~\ref{fig:thin-ellipse} illustrates this corridor argument, while the
ellipse packages the corridor size and distance penalty into the single area
formula~\eqref{eq:small-detour-area}.

The geometry also explains why the mean detour $\E[\Delta_X]$ in
formula~\eqref{eq:main-asymptotic} is larger than the $\lambda_Y^{-2}$ order
obtained when the responder distance is held at a fixed positive value. At
density $\lambda_Y$, the distance from a location to its nearest defibrillator
is of order $\lambda_Y^{-1/2}$. Thus, for any
fixed $c>0$, the event $S_X\le c\lambda_Y^{-1/2}$ asks the responder process,
which is the sparser of the two, to place a responder unusually close to the
victim. The responder
contact law then gives
\[
\Prob(S_X\le c\lambda_Y^{-1/2})
=
1-\exp\!\left(-\pi c^2\frac{\lambda_X}{\lambda_Y}\right)
\sim
\pi c^2\frac{\lambda_X}{\lambda_Y}.
\]

These near-victim configurations therefore have probability of order
$\lambda_X/\lambda_Y$, and when they occur a detour of order
$\lambda_Y^{-1/2}$ is possible, so probability times distance gives the mean
order $\lambda_X\lambda_Y^{-3/2}$. More generally, the same argument predicts
the $k$th moment order $\lambda_X\lambda_Y^{-(k+2)/2}$. Corollary~\ref{cor:moment-asymptotics}
supplies the constants.

\subsection{Responder-first detour moments}

The detour moments follow from the tail distribution of the detour.
Conditionally on
the contact distance $S_X=s$, Lemma~\ref{lem:DR-void-representation} gives the
detour tail probability $\exp[-\lambda_Y A_E(s,s+t)]$, and averaging over the
contact distance $S_X$ gives
\begin{equation}
\Prob(\Delta_X>t)
=
2\pi\lambda_X
\int_0^\infty
s\exp\!\left[-\pi\lambda_Xs^2-\lambda_Y A_E(s,s+t)\right]ds,
\qquad t\ge0.
\label{eq:Delta-tail}
\end{equation}
For a positive integer $k$, let $b_k$ denote
the volume of the unit ball in $\R^k$, so
$b_k=\pi^{k/2}/\Gamma(1+k/2)$.

\begin{proposition}[Responder-first detour moment reduction]
\label{prop:moments}
For every positive integer moment order $k$, the $k$th moment of the
responder-first detour is
\begin{equation}
\E[\Delta_X^k]
=
\frac{k}{b_k}
\lambda_X\lambda_Y^{-(k+2)/2}
\int_0^1
\frac{v\left(1-(1-v^2)^{1/2}\right)^{k-1}}
{\left(v/4+\eta^2(1-v^2)\right)^{(k+2)/2}}\,dv.
\label{eq:general-moment}
\end{equation}
For moment order $k=1$, formula~\eqref{eq:general-moment} reduces exactly to
the one-dimensional mean formula~\eqref{eq:profile}.
\end{proposition}

\begin{proof}
For the nonnegative detour $\Delta_X$, the tail integral identity is
\begin{equation}
\E[\Delta_X^k]
=k\int_0^\infty t^{k-1}\Prob(\Delta_X>t)\,dt.
\label{eq:moment-tail-identity}
\end{equation}
Insert formula~\eqref{eq:Delta-tail}, which gives a double integral over the
contact distance $s$ and the detour $t$. Replace the detour by the route
length $\ell=s+t$, so that $t=\ell-s$ and $dt=d\ell$, and integrate over the
contact distance $0<s<\ell$ first. As in the proof of
Lemma~\ref{lem:one-dimensional-reduction}, substitute $s=\ell\sin\phi$ with
$0\le\phi\le\pi/2$, so that $ds=\ell\cos\phi\,d\phi$, the factor from the tail
integral identity is $t^{k-1}=\ell^{k-1}(1-\sin\phi)^{k-1}$, and the ellipse
area is $A_E(\ell\sin\phi,\ell)=\pi\ell^2\cos\phi/4$. Define the angular rate
\begin{equation}
\kappa(\phi)
\eqdef
\lambda_X\sin^2\phi+\frac{\lambda_Y}{4}\cos\phi,
\label{eq:moment-angular-rate}
\end{equation}
which is the coefficient of $\pi\ell^2$ in the exponential decay. The moment
becomes
\begin{equation}
\E[\Delta_X^k]
=
2\pi k\lambda_X
\int_0^{\pi/2}
\sin\phi\cos\phi(1-\sin\phi)^{k-1}
\int_0^\infty \ell^{k+1}e^{-\pi\kappa(\phi)\ell^2}\,d\ell\,d\phi.
\label{eq:moment-polar-reduction}
\end{equation}
All terms are nonnegative, so Tonelli's theorem allows the changes in the
order of integration. The remaining radial integral is the gamma integral
\begin{equation}
\int_0^\infty \ell^{k+1}e^{-\pi\kappa(\phi)\ell^2}\,d\ell
=
\frac{\Gamma((k+2)/2)}
{2(\pi\kappa(\phi))^{(k+2)/2}}.
\label{eq:moment-gamma-integral}
\end{equation}
Factoring out $\lambda_Y^{(k+2)/2}$, using
$b_k^{-1}=\Gamma((k+2)/2)/\pi^{k/2}$, and setting $v=\cos\phi$ gives
formula~\eqref{eq:general-moment}.
\end{proof}

The geometric scaling argument now becomes an exact moment asymptotic.

\begin{corollary}[Dense defibrillator detour moments]
\label{cor:moment-asymptotics}
For each fixed positive integer moment order $k$, as the ratio
$\lambda_Y/\lambda_X$ of defibrillator density to responder density tends to
infinity,
\begin{equation}
\E[\Delta_X^k]
\sim
c_k\,\lambda_X\lambda_Y^{-(k+2)/2},
\label{eq:moment-asymptotic}
\end{equation}
where the dimensionless coefficient $c_k$ is
\begin{equation}
c_k
=
\frac{2^{k+2}k}{b_k}
\int_0^1
v^{-k/2}\left(1-(1-v^2)^{1/2}\right)^{k-1}\,dv.
\label{eq:ck}
\end{equation}
The first two coefficients are
\begin{equation}
c_1=8,
\qquad
c_2=32(1-\log 2)/\pi,
\label{eq:c1-c2}
\end{equation}
and the value $c_1=8$ recovers the mean asymptotic in
formula~\eqref{eq:main-asymptotic}.
\end{corollary}

\begin{proof}
The density limit $\lambda_Y/\lambda_X\to\infty$ is equivalent to
$\eta\to0$. In this limit,
\[
\frac{v}{4}+\eta^2(1-v^2)\longrightarrow\frac{v}{4},
\qquad v\in(0,1],
\]
and the integrand in formula~\eqref{eq:general-moment} increases monotonically
to
\[
2^{k+2}v^{-k/2}
\left(1-(1-v^2)^{1/2}\right)^{k-1}.
\]
Near the origin,
$1-(1-v^2)^{1/2}\sim v^2/2$, so this limiting integrand is of order
$v^{3k/2-2}$ and is integrable for every integer $k\geq1$. Monotone
convergence gives formulas~\eqref{eq:moment-asymptotic} and \eqref{eq:ck}.
For moment order $k=1$, the remaining integral is
$\int_0^1v^{-1/2}\,dv=2$, which gives coefficient $c_1=8$. For moment order
$k=2$,
\[
\int_0^1\frac{1-(1-v^2)^{1/2}}{v}\,dv=1-\log 2,
\]
which gives the stated coefficient $c_2$.
\end{proof}

\section{Discussion}
\label{sec:discussion}

The model gives exact answers for two sequential strategies that share the
same available string and first-hit picture. After the first choice, the
remaining search region is a disk for the defibrillator-first strategy and an
ellipse for the responder-first strategy. Once this first choice is fixed, the mapped route lengths form
a one-dimensional Poisson point process, and Corollary~\ref{cor:swept-area}
shows that the swept mass at first hit has a unit-mean exponential law. Pairing
the two exponential variables into their total and fractional split gives the
exact simulation in Proposition~\ref{prop:gamma-uniform-simulation} and the
moments in Corollary~\ref{cor:gamma-uniform-moments} without generating a
planar point pattern. Independent simulations reproduce either strategy separately but not
their joint dependence.

For the defibrillator-first strategy, the route length $L_Y$ is a sum of two
independent contact distances. The direct distance from the selected responder
to the victim is also Rayleigh distributed by
Lemma~\ref{lem:rayleigh-vector-addition}. Together these laws give the exact
mean detour in Proposition~\ref{prop:defibrillator-first-detour-mean}. For
the responder-first strategy, the ellipse gives the route distribution in
Proposition~\ref{prop:closed-form}, the exact mean detour in
Theorem~\ref{thm:mean} and all positive integer moments in
Proposition~\ref{prop:moments}. The critical square-root density ratio
in equation~\eqref{eq:eta-critical} tells us which strategy has the smaller
mean.

For every responder and defibrillator pattern, the two sequential routes also
bound the globally optimal route length $L^*$:
\begin{equation}
L^*\leq\min(L_X,L_Y).
\label{eq:global-upper-bound}
\end{equation}
% CITE-SHORTEST (restore when the shortest-distance paper is online):
% A separate paper chooses the responder and defibrillator jointly and uses these
% bounds~\citep{Keeler2026Shortest}.

When defibrillators are dense relative to responders, the two strategies
behave differently. Under the defibrillator-first strategy the mean extra
distance remains of order $\lambda_Y^{-1/2}$, whereas under the
responder-first strategy the responder can collect a defibrillator close to
the direct path, which gives the smaller order $\lambda_Y^{-3/2}$ in
formula~\eqref{eq:main-asymptotic} and the moment orders in
formula~\eqref{eq:moment-asymptotic}.

More broadly, the first-hit and swept region approach developed here should
prove useful for other fetching problems, in which an agent must collect a
resource before reaching a target.

The model is deliberately idealized. Euclidean distance, equal travel speeds,
constant availability, spatial homogeneity and Poisson placement leave out
features that matter in a real city. Roads, building access, opening hours and
non-Poisson defibrillator placement would change the numerical predictions.
The present calculation isolates a geometric effect that can be treated exactly
and used as a reference point for richer models.

\begingroup
\small
\bibliographystyle{plainnat}
\bibliography{paper_a}
\endgroup

\end{document}